\documentclass[11pt]{amsart}
\usepackage{amssymb,amsmath,amsthm,mathrsfs}
\usepackage[shortlabels]{enumitem}
\usepackage{xcolor}
\usepackage[colorlinks=true,linkcolor=blue!50!black,citecolor=green!35!black,urlcolor=blue!50!black]{hyperref}

\newtheorem{theorem}{Theorem}[section]
\newtheorem{lemma}[theorem]{Lemma}
\newtheorem{proposition}[theorem]{Proposition}
\newtheorem{corollary}[theorem]{Corollary}
\newtheorem{fact}[theorem]{Fact}
\newtheorem*{theorem*}{Theorem}
\newtheorem{mainthm}{Theorem}

\theoremstyle{definition}
\newtheorem{definition}[theorem]{Definition}
\newtheorem{remark}[theorem]{Remark}
\newtheorem{question}[theorem]{Question}

\newcommand{\bbH}{\mathbb H}
\newcommand{\QQ}{\mathbb Q}
\newcommand{\PP}{\mathbb P}
\newcommand{\RR}{\mathbb R}
\renewcommand{\a}{\mathfrak a}
\renewcommand{\c}{\mathfrak c}
\newcommand{\aT}{\mathfrak a_{\mathrm T}}
\newcommand{\A}{\mathcal A}
\newcommand{\E}{\mathcal E}
\newcommand{\Sc}{\mathcal S}
\newcommand{\N}{\mathcal N}

\DeclareMathOperator{\spec}{spec}
\DeclareMathOperator{\cf}{cf}
\DeclareMathOperator{\dom}{dom}
\DeclareMathOperator{\ran}{ran}
\DeclareMathOperator{\supp}{supp}
\DeclareMathOperator{\tr}{tr}
\DeclareMathOperator{\fib}{fib}
\DeclareMathOperator{\pcf}{pcf}
\DeclareMathOperator{\paut}{paut}
\newcommand{\restr}{\mathord{\upharpoonright}}
\newcommand{\forces}{\Vdash}
\newcommand{\cs}{\mathrel{\lessdot}}
\newcommand{\Bd}{\mathrm{Bd}}
\newcommand{\TP}{\mathrm{TP}}
\newcommand{\GCH}{\mathsf{GCH}}
\newcommand{\CH}{\mathsf{CH}}
\newcommand{\SCH}{\mathsf{SCH}}
\newcommand{\ZFC}{\mathsf{ZFC}}

\title{Mad spectra and the failure of SCH}
\author{Lukas Schembecker}
\address{Dr.~Lukas Schembecker, independent researcher}
\email{lukas.schembecker@pm.me}
\date{}

\begin{document}

\begin{abstract}
The mad spectrum $\spec(\a)$ is the set of cardinalities of infinite maximal almost disjoint families. Raghavan asked whether it is consistent that $\aleph_\omega\in\spec(\a)$ but $\aleph_{\omega+1}\notin\spec(\a)$. We show that if $\CH$ holds and $\aleph_\omega^{\aleph_0}=\aleph_{\omega+2}$, a failure of the singular cardinals hypothesis ($\SCH$), then Hechler's forcing for adding a mad family of size $\aleph_\omega$ forces $\spec(\a)=\{\aleph_1,\aleph_\omega,\aleph_{\omega+2}\}$. So the answer is positive relative to a measurable cardinal $\kappa$ with $o(\kappa)=\kappa^{++}$. The same method shows that, relative to the same large cardinal, the spectra of partitions of the real line into closed sets and into Borel sets can contain $\aleph_\omega$ without containing $\aleph_{\omega+1}$; this answers questions of Brian. The key new ingredient is a substitute for the $\Delta$-system lemma for countable supports at successors of singular cardinals, whose hypothesis follows from the failure of $\SCH$ by pcf theory. Without the use of large cardinals, Raghavan's question remains open, and we explain why one step of the argument of Shelah and Spinas for this case cannot be carried out in general.
\end{abstract}

\maketitle

\section{Introduction}\label{sec:intro}

A family $\A\subseteq[\omega]^\omega$ is \emph{almost disjoint} (a.d.) if any two distinct members have finite intersection, and \emph{mad} if moreover it is maximal with this property. The \emph{mad spectrum} is
\[
\spec(\a)=\{|\A|:\A\text{ is an infinite mad family}\},
\]
so that $\a=\min\spec(\a)$. Every infinite mad family is uncountable, and $\c=\max\spec(\a)$; in particular, $\max\spec(\a)$ has uncountable cofinality. Hechler showed that $\spec(\a)$ is closed under singular limits, and that any set of uncountable cardinals can be included in the mad spectrum of a ccc extension \cite{Hec72}.

It is harder to realize a given set $C$ as the exact spectrum, since the cardinals outside $C$ have to be excluded, and no full characterization of the possible mad spectra is known. Under $\GCH$, however, Blass proved the following \cite[Thm.~9]{Bla93}.

\begin{theorem*}[Blass]
Assume $\GCH$, and let $C$ be a closed set of uncountable cardinals that contains $\aleph_1$, all uncountable cardinals $\le|C|$, and the immediate successor of each of its members of cofinality $\omega$. Then there is a ccc forcing that forces $\spec(\a)=C$.
\end{theorem*}

In \cite{Bla93} the theorem is stated for a larger class of cardinals, the $\Pi^0_2$-characteristics. It contains the size of every infinite mad family \cite[Lemma~10]{Bla93}, and the forcing adds mad families of all sizes in $C$ \cite[Lemma~12]{Bla93}.

Raghavan asked whether the last condition, the \emph{successor condition}
\begin{equation}\tag{S}
\nu\in C\text{ and }\cf\nu=\omega\ \Longrightarrow\ \nu^+\in C,
\end{equation}
is necessary for mad spectra; in particular, whether it is consistent that $\aleph_\omega\in\spec(\a)$ but $\aleph_{\omega+1}\notin\spec(\a)$.

Shelah and Spinas \cite{ShSp15} weakened the closure of $C$ under all limits to closure under singular limits, removed the condition on $|C|$, and replaced $\aleph_1\in C$ by the requirements that $\min C$ is regular and $(\max C)^{<\min C}=\max C$. They also stated that (S) is not needed, by a refined argument for excluding cardinals from the spectrum; this would answer Raghavan's question positively. We show that the answer is indeed positive if $\SCH$ fails at $\aleph_\omega$, but that their assumptions do not suffice for one step of their argument: under $\GCH$, for instance, this step cannot be carried out in general.

For partitions of the real line the analogous question was studied by Brian. Let $\spec(\mathrm{Borel})$ and $\spec(\mathrm{closed})$ be the sets of sizes of partitions of $\RR$ into uncountably many Borel sets or closed sets, respectively; the latter is the spectrum of $\aT$ \cite{Bri24a,FSch25}. Brian realized many spectra satisfying (S) \cite[Thm.~3.2]{Bri24a}, under a bound on $|C|$, which was removed in \cite[Main Thm.~3.1]{FSch25} when $\aleph_1\in C$, and asked whether (S) is needed \cite[Q.~3.14]{Bri24a}. In \cite{Bri24b} he showed that it is if $0^\dagger$ does not exist: then $\nu\in\spec(\mathrm{Borel})$ and $\cf\nu=\omega$ imply $\nu^+\in\spec(\mathrm{Borel})$ \cite[Thm.~3.3]{Bri24b}, and the same holds for $\spec(\mathrm{closed})$. He asked whether (S) can fail relative to large cardinals \cite[Qs.~3.4, 3.5]{Bri24b}.

\subsection*{Results}
Our main results answer the questions of Raghavan and Brian from a failure of the singular cardinals hypothesis ($\SCH$) at $\aleph_\omega$.

\begin{mainthm}\label{thmA}
Assume $\CH$ and $\aleph_\omega^{\aleph_0}=\aleph_{\omega+2}$. Then Hechler's forcing $\bbH_{\aleph_\omega}$ for adding a mad family of size $\aleph_\omega$ forces $\spec(\a)=\{\aleph_1,\aleph_\omega,\aleph_{\omega+2}\}$.
\end{mainthm}

Ground models as in Theorem~\ref{thmA} exist if there is a measurable cardinal $\kappa$ with $o(\kappa)=\kappa^{++}$ (Gitik, Woodin; see \cite[Thm.~36.4]{Jec03}). So this large cardinal hypothesis implies the consistency of $\aleph_\omega\in\spec(\a)\not\ni\aleph_{\omega+1}$ (Corollary~\ref{cor:con}).

Theorem~\ref{thmA} is an instance of an exclusion theorem that holds for every product of Hechler forcings (Theorem~\ref{thm:exclusion}). In particular, this theorem applies to the product of Shelah and Spinas \cite[Thm.~3.1]{ShSp15}, and with one additional lemma it extends to their iteration \cite[Thm.~4.1]{ShSp15}. For instance, assume that $\GCH$ holds below $\aleph_\omega$ and $\aleph_\omega^{\aleph_0}=\aleph_{\omega+2}$, and let $C$ be a set of uncountable cardinals that is closed under singular limits, with $\min C<\aleph_\omega$ and $\max C=\aleph_{\omega+2}$. Then their iteration $\PP_C$ forces $\spec(\a)=C$, and if $\min C=\aleph_1$, so does their product $\QQ_C$ (Corollaries~\ref{cor:QC-spec} and~\ref{cor:PC}).

\begin{mainthm}\label{thmB}
Assume $\CH$ and $\aleph_\omega^{\aleph_0}=\aleph_{\omega+2}$. Then the variant of Brian's forcing \cite{Bri24a} from \cite{FSch25}, for the set $C=\{\aleph_1,\aleph_\omega,\aleph_{\omega+2}\}$, forces $\spec(\mathrm{closed})=\spec(\mathrm{Borel})=C$.
\end{mainthm}

Theorem~\ref{thmB} answers \cite[Q.~3.14]{Bri24a} and \cite[Qs.~3.4, 3.5]{Bri24b}. By Brian's theorem quoted above, some large cardinal is needed for it. For mad families we do not know whether large cardinals are needed (Section~\ref{sec:questions}).

\subsection*{Outline of the proof}
To show that a cardinal $\lambda$ is not in the spectrum after a forcing with many symmetries, one copies a member of a given a.d.\ family of size $\lambda$ onto a new name, by an isomorphism between complete subforcings that fixes another given member \cite[Prop.~3.1]{Bre02}, \cite{ShSp15}. In Section~\ref{sec:copy} we isolate what this needs: a \emph{thread} (Definition~\ref{def:thread}), a countable sequence of coordinates which, seen from the support of any given member, looks like the support of some other member. Intuitively, a thread is a weak form of the root of a $\Delta$-system: a root is a common part of the supports of many members, whereas a thread only has to look like such a common part from each given support. If $\lambda$ is regular and $\mu^{\aleph_0}<\lambda$ for all $\mu<\lambda$, the $\Delta$-system lemma provides roots, and hence threads. At $\lambda=\nu^+$ with $\cf\nu=\omega$ this counting fails, since $\nu^{\aleph_0}\ge\nu^+$. Our main combinatorial result, Theorem~\ref{thm:trace}, provides threads at $\nu^+$ from a pcf hypothesis that, for $\nu=\aleph_\omega$, holds exactly when $\SCH$ fails at $\nu$. It is sharp: under $\GCH$ some families have no threads (Proposition~\ref{prop:sharp}).

\subsection*{The argument of Shelah and Spinas}
For $\lambda=\nu^+$ with $\nu\in C$ singular of countable cofinality, the proofs of \cite[Thms.~3.1, 4.1]{ShSp15} replace the $\Delta$-system lemma by a decomposition of the supports due to Shelah \cite{Sh620}. In Section~\ref{sec:shsp} we show that one step of this argument, the choice of fresh coordinates for the new name, cannot be carried out for all families: under $\GCH$ there is an a.d.\ family for which no fresh coordinates exist, and no copy of a member under an isomorphism that fixes another member can serve as the new name. As far as we can see, the case $\lambda=\nu^+$ of their theorems is therefore open without the assumption of some large cardinals, and thus also Raghavan's question.

\subsection*{Organization}
Section~\ref{sec:prelim} collects preliminaries. Section~\ref{sec:copy} formulates the isomorphism-of-names argument for a general class of forcings, and Section~\ref{sec:threads} provides the threads it needs. Section~\ref{sec:mad} proves Theorem~\ref{thmA} and applies the method to the product and the iteration of Shelah and Spinas, and Section~\ref{sec:borel} proves Theorem~\ref{thmB}. Section~\ref{sec:shsp} discusses the argument of \cite{ShSp15} in more detail, and Section~\ref{sec:questions} discusses further questions.

\subsection*{AI disclosure}
The author made substantial use of large language models (Claude Opus 5.6 and Claude Fable 5.2, by Anthropic), both in developing the results and in writing them up. The results grew out of a back-and-forth discussion of ideas, starting from the author's previous work in this area. The originality of these ideas cannot be meaningfully divided between the author and the models, and the author does not attempt to do so. The author has taken care to attribute all ideas to their sources, and has restructured and simplified the presentation and the proofs to meet the standards of the author's previous papers. The author has checked all results personally, without the use of AI, and takes full responsibility for every part of this paper.

\section{Preliminaries}\label{sec:prelim}

We fix notation, recall Hechler's forcing and its products, and state the facts from cardinal arithmetic, large cardinals and pcf theory that we use.

\subsection{Notation}
For regular cardinals $\theta_n$ and $f,g\in\prod_{n<\omega}\theta_n$ we write $f<^*g$ if $f(n)<g(n)$ for all but finitely many $n$. Following \cite[\S2]{AM10}, a partial order is \emph{$\lambda$-directed} if every set of fewer than $\lambda$ elements has an upper bound; in $(\prod_n\theta_n,<^*)$, an upper bound of a family $\mathcal F$ is a $g\in\prod_n\theta_n$ with $f<^*g$ for all $f\in\mathcal F$. For a cardinal $\nu$, $\cf([\nu]^{\aleph_0})$ is the cofinality of the partial order $([\nu]^{\aleph_0},\subseteq)$; recall that $\nu^{\aleph_0}=\cf([\nu]^{\aleph_0})\cdot2^{\aleph_0}$ \cite[(14.37)]{AM10}.

In a forcing notion $q\le p$ means that $q$ is stronger than $p$, and $\PP'\cs\PP$ means that $\PP'$ is a complete suborder of $\PP$. A \emph{nice name} for a subset of $\omega$ is a name $\dot x=\bigcup_n\{\check n\}\times A_n$ with antichains $A_n$. For ccc forcings every name for a subset of $\omega$ is forced to be equal to a nice name involving only countably many conditions.

\subsection{Hechler's forcing}

\begin{definition}[Hechler \cite{Hec72}]\label{def:hechler}
For a set $I$, the forcing $\bbH_I$ consists of the finite partial functions $p\colon F_p\times n_p\to2$ with $F_p\in[I]^{<\omega}$ and $n_p<\omega$. We let $q\le p$ if $q\supseteq p$ and for every $n\in[n_p,n_q)$ at most one $i\in F_p$ satisfies $q(i,n)=1$. For a generic filter $G$ and $i\in I$ let $A_i=\{n:\exists p\in G\ p(i,n)=1\}$.
\end{definition}

Row $i$ of a condition is an initial segment of the characteristic function of $A_i$; once two indices occur in a condition, their rows are disjoint above its height. So the sets $A_i$ are pairwise almost disjoint.

\begin{fact}[\cite{Hec72}; see \cite{BF11}]\label{fact:hechler}
$\bbH_I$ is Knaster, $\bbH_J\cs\bbH_I$ for $J\subseteq I$, and if $I$ is uncountable, then $\bbH_I$ forces that $\{A_i:i\in I\}$ is a mad family of size $|I|$.
\end{fact}

To realize several cardinals at once we use products of such forcings.

\begin{definition}\label{def:product}
Let $\bar\mu=\langle\mu_c:c\in K\rangle$ be a nonempty family of infinite cardinals. Let $I_{\bar\mu}=\bigcup_{c\in K}\{c\}\times\mu_c$. The forcing $\bbH_{\bar\mu}$ is the finite support product of the forcings $\bbH_{\mu_c}$, $c\in K$. Put $\supp(p)=\{(c,\alpha):c\in\dom(p),\ \alpha\in F_{p(c)}\}$. For $X\subseteq I_{\bar\mu}$ let $\bbH_{\bar\mu}\restr X=\{p:\supp(p)\subseteq X\}$. The support of a nice name is the union of the supports of the conditions in it. We write $A_{(c,\alpha)}$ for the generic set with index $\alpha$ in the factor $c$, and $\A_c=\{A_{(c,\alpha)}:\alpha<\mu_c\}$.
\end{definition}

\begin{fact}\label{fact:product}
Let $\bbH=\bbH_{\bar\mu}$ be as in Definition~\ref{def:product}.
\begin{enumerate}
\item $\bbH$ is Knaster.
\item For $X\subseteq I_{\bar\mu}$, $\bbH\restr X\cs\bbH$.
\item If $\mu_c$ is uncountable, then $\bbH$ forces that $\A_c$ is a mad family of size $\mu_c$.
\item $\bbH$ forces $\c=(|I_{\bar\mu}|^{\aleph_0})^V$.
\item If $X\subseteq I_{\bar\mu}$ is countable and nonempty, then $\bbH\restr X$ is countable and atomless, hence forcing equivalent to Cohen forcing. Every nice $\bbH$-name for a subset of $\omega$ has countable support.
\end{enumerate}
Items (1)--(3) are proved as in \cite[Claims~2.3, 2.5, 2.8, Prop.~2.10]{ShSp15}, and (4), (5) are standard.
\end{fact}

\begin{fact}[Kunen {\cite[Ch.~VIII, Thm.~2.3]{Kun80}}]\label{fact:kunen}
Assume $\CH$. There is a mad family of size $\aleph_1$ which remains mad after adding a Cohen real.
\end{fact}

By Fact~\ref{fact:product}(2),(5), every real in an extension by $\bbH_{\bar\mu}$ lies in an extension of $V$ by a single Cohen real. Hence:

\begin{corollary}\label{cor:aleph1}
Assume $\CH$. Then $\bbH_{\bar\mu}$ forces $\aleph_1\in\spec(\a)$, for every family $\bar\mu$ of infinite cardinals.
\end{corollary}
\begin{proof}
Let $\A$ be as in Fact~\ref{fact:kunen}, and let $G$ be $\bbH_{\bar\mu}$-generic over $V$. As $\bbH_{\bar\mu}$ is ccc, $\A$ is still an a.d.\ family of size $\aleph_1$ in $V[G]$. Let $x\in V[G]$ be an infinite subset of $\omega$ and $\dot x$ a nice name for it, with countable support $X$. Then $\dot x$ is a $\bbH_{\bar\mu}\restr X$-name, so $x\in V[G\cap\bbH_{\bar\mu}\restr X]$, which is $V$ if $X=\emptyset$ and an extension of $V$ by a Cohen real otherwise (Fact~\ref{fact:product}(2), (5)). There $\A$ is mad, so $x$ meets some member of $\A$ in an infinite set. Hence $\A$ is mad in $V[G]$.
\end{proof}

\subsection{Cardinal arithmetic and large cardinals}
By Hausdorff's formula, $(\kappa^+)^{\aleph_0}=\kappa^+\cdot\kappa^{\aleph_0}$. The singular cardinals hypothesis at a singular $\nu$ with $2^{\cf\nu}<\nu$ says that $\nu^{\cf\nu}=\nu^+$; for $\nu=\aleph_\omega$ and $2^{\aleph_0}<\aleph_\omega$ it says $\aleph_\omega^{\aleph_0}=\aleph_{\omega+1}$.

\begin{fact}\label{fact:LC}
\begin{enumerate}
\item (Gitik, Woodin) If there is a measurable cardinal $\kappa$ with $o(\kappa)=\kappa^{++}$, then in some generic extension $\GCH$ holds below $\aleph_\omega$ and $2^{\aleph_\omega}=\aleph_{\omega+2}$ \cite[Thm.~36.4]{Jec03}.
\item If there is a supercompact cardinal, then for every $\alpha<\omega_1$ there is a model in which $\GCH$ holds below $\aleph_\omega$ and $2^{\aleph_\omega}=\aleph_{\omega+\alpha+1}$ \cite[Thm.~36.5]{Jec03}.
\item (Gitik) The failure of $\SCH$ is equiconsistent with the existence of a measurable cardinal $\kappa$ with $o(\kappa)=\kappa^{++}$ \cite[Thm.~36.1 and the notes to Ch.~36]{Jec03}.
\end{enumerate}
\end{fact}
In the models of (1) and (2), $\aleph_\omega$ is a strong limit cardinal, so $\aleph_\omega^{\aleph_0}=2^{\aleph_\omega}$, and $\CH$ holds.

\subsection{pcf theory}
A set $A$ of regular cardinals is \emph{progressive} if $|A|<\min A$ \cite[Notation~3.3]{AM10}. For such $A$, $\pcf(A)$ is the set of cofinalities of the ultraproducts $\prod A/D$, $D$ an ultrafilter on $A$, and for a cardinal $\lambda$ we let $J_{<\lambda}[A]=\{b\subseteq A:\pcf(b)\subseteq\lambda\}$ and $J_{\le\lambda}[A]=J_{<\lambda^+}[A]$. Whether $b\in J_{<\lambda}[A]$ depends only on $b$, so $J_{<\lambda}[B]=J_{<\lambda}[A]\cap\mathcal P(B)$ for $B\subseteq A$ \cite[\S3.1]{AM10}.

\begin{fact}[Shelah \cite{She94}; see \cite{AM10}]\label{fact:pcf}
Let $A$ be a progressive set of regular cardinals.
\begin{enumerate}
\item $J_{<\lambda}[A]$ is an ideal, and $\prod A/J_{<\lambda}[A]$ is $\lambda$-directed \cite[\S3.1, Thm.~3.4]{AM10}.
\item $\pcf(A)$ has a largest element \cite[Cor.~3.7]{AM10}.
\item If $\lambda\in\pcf(A)$, there is $b_\lambda\subseteq A$ with $J_{\le\lambda}[A]=J_{<\lambda}[A]+b_\lambda$ \cite[Thm.~4.8]{AM10}; and for every $\lambda$ the ideal $J_{<\lambda}[A]$ is generated by the sets $b_\mu$, $\mu\in\pcf(A)\cap\lambda$ \cite[Cor.~4.12]{AM10}.
\item $\cf(\prod A,<)=\max\pcf(A)$, where $<$ is the everywhere order \cite[Thm.~4.4]{AM10}.
\item If $\nu=\aleph_{\alpha+\omega}$ and $\aleph_{\alpha+1}^{\aleph_0}<\nu$, then $\max\pcf\{\aleph_{\alpha+n}:1\le n<\omega\}=\nu^{\aleph_0}$.
\end{enumerate}
\end{fact}
For $\alpha=0$, item (5) is the example after \cite[Thm.~5.11]{AM10}. In general, let $A=\{\aleph_{\alpha+n}:1\le n<\omega\}$. Then $\max\pcf(A)=\cf(\prod A,<)\le\nu^{\aleph_0}$ by (4). Conversely, $A$ is the set of regular cardinals between $\aleph_\alpha$ and $\nu$, so $\cf([\nu]^{\aleph_\alpha})=\max\pcf(A)$ by \cite[Thm.~5.11]{AM10} with $\kappa=\aleph_\alpha$, and thus $\cf([\nu]^{\aleph_0})\le\cf([\nu]^{\aleph_\alpha})\cdot\cf([\aleph_\alpha]^{\aleph_0})\le\max\pcf(A)\cdot\aleph_\alpha^{\aleph_0}$ by \cite[Lemma~5.10(1)]{AM10}. So, by \cite[(14.37)]{AM10}, $\nu^{\aleph_0}=\cf([\nu]^{\aleph_0})\cdot2^{\aleph_0}\le\max\pcf(A)\cdot\aleph_\alpha^{\aleph_0}$, which is $\max\pcf(A)$ since $\aleph_\alpha^{\aleph_0}<\nu\le\max\pcf(A)$.

\section{Copying names}\label{sec:copy}

Let $\langle\dot x_\xi:\xi<\lambda\rangle$ be names for an a.d.\ family. To show that it is not maximal, one looks for a new name $\dot x^*$ such that for each $\eta$ there are $\gamma\ne\eta$ and an isomorphism of complete subforcings that fixes $\dot x_\eta$ and maps $\dot x_\gamma$ to $\dot x^*$. Then $\dot x^*$ is a.d.\ from $\dot x_\eta$ because $\dot x_\gamma$ is. This is the folklore argument for the Cohen model \cite[Prop.~3.1]{Bre02}, refined by Shelah and Spinas for products of Hechler forcings \cite{ShSp15}. We formulate the argument once, for an abstract class of forcings with many partial isomorphisms, and isolate the combinatorial object it needs (Definition~\ref{def:thread}). This way one theorem covers Hechler forcing, its products and the forcing of \cite{FSch25} for $\aT$ (Section~\ref{sec:borel}), and its proof carries over to the iteration of Shelah and Spinas (Section~\ref{subsec:PC}).

\subsection{Symmetric systems}
In a symmetric system the conditions and names live on countable sets of indices and fibers, and they can be transported along partial bijections that respect the fibers. In a product of Hechler forcings the fibers are the factors; in the forcing of \cite{FSch25} for $\aT$ each fiber indexes the Cohen reals that generate one of the added partitions (Lemma~\ref{lem:aT-sym}). In both, any two fibers may be exchanged by an isomorphism between complete subforcings, even when their sizes differ.

\begin{definition}\label{def:symsys}
A \emph{symmetric system} consists of the following.
\begin{enumerate}
\item A ccc forcing $\PP$. Let $\N$ be the set of nice $\PP$-names for subsets of $\omega$.
\item Disjoint sets $I$ (indices) and $K$ (fibers) with a map $\fib\colon I\to K$ such that every fiber $I_c=\fib^{-1}\{c\}$ is infinite. We put $\fib(c)=c$ for $c\in K$.
\item A countable set $\supp(z)\subseteq I\cup K$ for every $z\in\PP\cup\N$.
\item For all \emph{admissible maps} $\varphi,\psi$ and every $z\in\PP\cup\N$ with $\supp(z)\subseteq\dom(\varphi)$ an object $\bar\varphi(z)$, a condition if $z$ is one and an element of $\N$ if $z\in\N$, such that
 \begin{enumerate}[(S1)]
 \item $\supp(\bar\varphi(z))=\varphi[\supp(z)]$;
 \item $\bar\varphi(z)=\bar\psi(z)$ if $\varphi$ and $\psi$ agree on $\supp(z)$;
 \item $\overline{\psi\circ\varphi}(z)=\bar\psi(\bar\varphi(z))$ whenever defined, and $\overline{\mathrm{id}}(z)=z$.
 \end{enumerate}
 Here an admissible map is an injection $\varphi\colon X\to I\cup K$ with $X\subseteq I\cup K$ countable that maps indices to indices and fibers to fibers, such that $\fib(x)=\fib(y)\iff\fib(\varphi(x))=\fib(\varphi(y))$ for all $x,y\in X$.
\item A cardinal $\varkappa$ such that for every countable $X\subseteq I\cup K$ at most $\varkappa$ names in $\N$ have support contained in $X$.
\end{enumerate}
\end{definition}

An admissible map may send the indices of one fiber to indices of a fiber of a different size, as in \cite[Def.~2.7(4)]{ShSp15} or \cite[Def.~8.1]{FSch25}: only the partition of the indices into fibers matters.

\begin{definition}\label{def:invariant}
A formula $R(x,y)$ is \emph{invariant} if for every admissible $\varphi$, every $q\in\PP$ and all $\dot x,\dot y\in\N$ with supports in $\dom(\varphi)$, $q\forces R(\dot x,\dot y)$ implies $\bar\varphi(q)\forces R(\bar\varphi(\dot x),\bar\varphi(\dot y))$.
\end{definition}

Products of Hechler forcings are the main example.

\begin{lemma}\label{lem:hechler-sym}
Let $\bar\mu=\langle\mu_c:c\in K\rangle$ be a family of infinite cardinals. With $I=I_{\bar\mu}$, $\fib(c,\alpha)=c$, the supports of Definition~\ref{def:product}, and $\bar\varphi$ the induced transport of conditions and names along $\varphi$, the forcing $\bbH_{\bar\mu}$ is a symmetric system with $\varkappa=2^{\aleph_0}$. The formula
\[
R_{\mathrm{ad}}(x,y):\quad x,y\in[\omega]^\omega\text{ and }x\cap y\text{ is finite}
\]
is invariant.
\end{lemma}
\begin{proof}
Write $\bbH=\bbH_{\bar\mu}$. Clauses (1)--(3) of Definition~\ref{def:symsys} hold: $\bbH$ is ccc by Fact~\ref{fact:product}(1), every fiber $\{c\}\times\mu_c$ is infinite, and supports are countable by the ccc.

An admissible map $\varphi$ acts on a condition $p$ with $\supp(p)\subseteq\dom(\varphi)$ by moving its rows: row $\varphi(c,\alpha)$ of $\bar\varphi(p)$ is row $(c,\alpha)$ of $p$. As $\varphi$ respects fibers, $\bar\varphi(p)$ is a condition, and as the order of $\bbH$ compares only rows of the same factor, $\bar\varphi$ is an isomorphism from $\bbH\restr X$ onto $\bbH\restr\varphi[X]$, where $X=\dom(\varphi)\cap I$. Applied to the conditions in a nice name it gives a nice name, by Fact~\ref{fact:product}(2), and (S1)--(S3) are clear. A nice name with support in a countable set $Z$ is a subset of the countable set $\omega\times(\bbH\restr(Z\cap I))$, so $\varkappa=2^{\aleph_0}$ works.

For invariance, let $\varphi$ be admissible, $X=\dom(\varphi)\cap I$ and $Y=\varphi[X]$. As $R_{\mathrm{ad}}$ is arithmetic and $\bbH\restr X,\bbH\restr Y\cs\bbH$, a condition in $\bbH\restr X$ forces $R_{\mathrm{ad}}$ of two $\bbH\restr X$-names in $\bbH$ if and only if it does so in $\bbH\restr X$, and likewise for $Y$. Since the isomorphism $\bar\varphi$ preserves the forcing relation, $q\forces R_{\mathrm{ad}}(\dot x,\dot y)$ implies $\bar\varphi(q)\forces R_{\mathrm{ad}}(\bar\varphi(\dot x),\bar\varphi(\dot y))$.
\end{proof}

\subsection{Threads}
Let $\langle\dot x_\xi:\xi<\lambda\rangle$ be the given names and $\theta\le\lambda$ regular. In the proof of Theorem~\ref{thm:copy} each name is coded by a sequence enumerating its support, a countable subset of $\hat I=I\cup K$; copying one name onto another sends the $k$-th entry of its code to the $k$-th entry of the other code. Classically, the $\Delta$-system lemma gives $\theta$ names whose supports form a $\Delta$-system, and a pigeonhole puts the root at the same positions of all their codes. The new name $\dot x^*$ keeps the root and gets fresh indices at all other positions. Seen from the support $S$ of a given name $\dot x_\eta$, it looks like some member $\dot x_\gamma$: an admissible map that is the identity on $S$ sends $\dot x_\gamma$ to $\dot x^*$, and invariance turns $R(\dot x_\gamma,\dot x_\eta)$ into $R(\dot x^*,\dot x_\eta)$. Intuitively, a thread is a weak form of the root of a $\Delta$-system, and it retains exactly what this argument needs. In Definition~\ref{def:thread}, $\E$ consists of the codes of the $\theta$ members, $\Sc$ of the supports of all given names, the thread $r^*$ is the part of the code that the new name keeps, a partial function on positions, and the positions outside its domain get fresh indices. Unlike in a $\Delta$-system, the members need not be pairwise disjoint outside $\dom(r^*)$; instead, seen from each $S\in\Sc$, infinitely many of them look like $r^*$. The $\Delta$-system lemma provides threads if $\mu^{\aleph_0}<\theta$ for all $\mu<\theta$, and Theorem~\ref{thm:trace} provides them at $\theta=\nu^+$ under a pcf hypothesis (Section~\ref{sec:threads}), so both arguments go through Theorem~\ref{thm:copy}.

\begin{definition}\label{def:thread}
For a function $e$ with $\dom(e)\subseteq\omega$ and a set $S$, the \emph{trace} of $e$ on $S$ is $\tr_S(e)=\{(k,e(k)):k\in\dom(e),\ e(k)\in S\}$. Let $\hat I$ be a set, $\E\subseteq{}^\omega\hat I$, $\Sc$ a family of countable subsets of $\hat I$, and $\theta$ a cardinal. A \emph{$\theta$-thread} for $(\E,\Sc)$ is a function $r^*$ with $\dom(r^*)\subseteq\omega$ and $\ran(r^*)\subseteq\hat I$ such that
\begin{enumerate}[(a)]
\item for every $S\in\Sc$ the set $\E_S=\{e\in\E:\tr_S(e)=\tr_S(r^*)\}$ is infinite;
\item for every finite $a\subseteq\dom(r^*)$ some $e\in\E$ extends $r^*\restr a$;
\item for every $k\in\omega\setminus\dom(r^*)$ and every finite $a\subseteq\dom(r^*)$, $|\{e(k):e\in\E,\ r^*\restr a\subseteq e\}|\ge\theta$.
\end{enumerate}
\end{definition}

Clause (a) is what the comparison with a given name $\dot x_\eta$ needs: a member $e\in\E_S$ has the same trace on $S$ as $r^*$, so the two cannot be told apart by looking at $S$ only. Clause (b) says that every finite part of $r^*$ occurs in a member. The positions in $\omega\setminus\dom(r^*)$ are \emph{free}: $r^*$ says nothing there, and by (c) the members take at least $\theta$ values there; with hypothesis (2) of Theorem~\ref{thm:copy} this leaves room for fresh indices (Remark~\ref{rem:fresh}). Note that (c) implies (b) unless $r^*$ is total.

\begin{definition}\label{def:TP}
For cardinals $\theta\le\lambda$, the \emph{thread property} $\TP(\theta,\lambda)$ says: for every set $\hat I$, every $\E\subseteq{}^\omega\hat I$ of size $\theta$ and every family $\Sc$ of at most $\lambda$ countable subsets of $\hat I$, the pair $(\E,\Sc)$ has a $\theta$-thread.
\end{definition}

Unlike the root of a $\Delta$-system, $r^*$ need not be contained in any member. Every finite part of $r^*$ occurs in some member, and from each $S\in\Sc$ infinitely many members look like $r^*$, but different sets $S$ may need different members: $r^*$ is threaded through the family rather than shared by it.

\subsection{The General Isomorphic Names Theorem}
In this section we prove a general iso\-mor\-phism-of-names theorem for arbitrary symmetric systems and apply it to products of Hechler forcings.

\begin{theorem}[General Isomorphic Names Theorem]\label{thm:copy}
Let a symmetric system and an invariant formula $R$ be given, and let $\theta\le\lambda$ be infinite cardinals such that
\begin{enumerate}
\item $\theta$ is regular and $\theta>\varkappa+2^{\aleph_0}$;
\item neither $|K|$ nor the cardinality of a fiber $I_c$ lies in the interval $[\theta,\lambda]$;
\item $\TP(\theta,\lambda)$ holds.
\end{enumerate}
Let $q\in\PP$, and let $\dot x_\xi\in\N$, $\xi<\lambda$, be pairwise distinct names with $q\forces R(\dot x_\xi,\dot x_\eta)$ for all $\xi\ne\eta$. Then there is $\dot x^*\in\N$ with $q\forces R(\dot x^*,\dot x_\eta)$ for every $\eta<\lambda$.
\end{theorem}

The proof codes each name by an injective enumeration of a countable set containing its support; as in \cite[proof of Thm.~3.1]{ShSp15}, the fibers are coded as additional positions. After a pigeonhole argument, $\theta$ names have the same pattern, and the thread property is applied to their codes and to the supports of all given names. The new name is the common pattern copied onto a new code, which agrees with the thread on its domain and takes fresh values at the free positions.
\begin{proof}
Let $\hat I=I\cup K$. For $\xi<\lambda$ fix a countably infinite set $Z_\xi\subseteq\hat I$ that contains $\supp(\dot x_\xi)\cup\supp(q)$ and is closed under $\fib$, and a bijection $e_\xi\colon\omega\to Z_\xi$, the \emph{code} of $\dot x_\xi$. An injective sequence $e\colon\omega\to\hat I$ has \emph{shape} $\sigma\colon\omega\to\omega$ if $e(\sigma(k))=\fib(e(k))$ for every $k$; so $\sigma(k)$ is the position of the fiber of $e(k)$, and $\sigma(k)=k$ if and only if $e(k)$ is a fiber. Every code has a unique shape, as $Z_\xi$ is closed under $\fib$. If $e$ and $e'$ have the same shape $\sigma$, then $e'\circ e^{-1}$ is admissible: it maps indices to indices and fibers to fibers, and $\fib(e(k))=\fib(e(k'))$ iff $\sigma(k)=\sigma(k')$ iff $\fib(e'(k))=\fib(e'(k'))$.

There are at most $2^{\aleph_0}$ shapes; for each shape $\sigma$ that occurs fix $\xi_\sigma$ whose code has shape $\sigma$. If the code of $\dot x_\xi$ has shape $\sigma$, let $\psi_\xi=e_{\xi_\sigma}\circ e_\xi^{-1}$; by (S1) the name $\bar\psi_\xi(\dot x_\xi)$ has support in $Z_{\xi_\sigma}$. The \emph{pattern} of $\dot x_\xi$ is the pair $(\sigma,\bar\psi_\xi(\dot x_\xi))$. By Definition~\ref{def:symsys}(5) there are at most $2^{\aleph_0}\cdot\varkappa<\theta$ patterns. Since $\theta$ is regular and $\theta\le\lambda$, there is a set $\Xi\subseteq\lambda$ of size $\theta$ on which the pattern is constant, say equal to $(\sigma,\dot y)$. Distinct $\xi,\zeta\in\Xi$ have distinct codes: if $e_\xi=e_\zeta$, then $\psi_\xi=\psi_\zeta$, and applying $\overline{\psi_\xi^{-1}}$ to $\bar\psi_\xi(\dot x_\xi)=\dot y=\bar\psi_\zeta(\dot x_\zeta)$ gives $\dot x_\xi=\dot x_\zeta$ by (S3). Let $\E=\{e_\xi:\xi\in\Xi\}$. Then $|\E|=\theta$, and all members of $\E$ are injective and have shape $\sigma$.

Let $\Sc=\{Z_\eta:\eta<\lambda\}$ and $U=\bigcup\Sc$, so $|U|\le\lambda$ and $U$ is closed under $\fib$. By $\TP(\theta,\lambda)$ there is a $\theta$-thread $r^*$ for $(\E,\Sc)$. By clause (b), every finite part of $r^*$ is part of a member of $\E$. Hence $r^*$ is injective, $r^*(k)$ is a fiber exactly at the fiber positions $k\in\dom(r^*)$, and $\fib(r^*(k))=r^*(\sigma(k))$ whenever $k,\sigma(k)\in\dom(r^*)$. Moreover, $k\in\dom(r^*)$ implies $\sigma(k)\in\dom(r^*)$: all members extending $r^*\restr\{k\}$ have the same value $\fib(r^*(k))$ at $\sigma(k)$, which by clause (c) is impossible at a free position. In particular, the fibers of the indices in $\ran(r^*)$ lie in $\ran(r^*)$.

We extend $r^*$ to a new code $e^*\colon\omega\to\hat I$ by choosing values at the free positions $k\in\omega\setminus\dom(r^*)$ outside $U\cup\ran(r^*)$.
\begin{itemize}
\item If $k$ is a fiber position, the members of $\E$ take at least $\theta$ values in $K$ at $k$ by (c). So $|K|\ge\theta$, hence $|K|>\lambda$ by (2), and we choose distinct fibers $e^*(k)\notin U\cup\ran(r^*)$ for all such $k$.
\item If $k$ is an index position and $\sigma(k)\in\dom(r^*)$, let $c=r^*(\sigma(k))$. By (c) with $a=\{\sigma(k)\}$, the members with value $c$ at $\sigma(k)$ take at least $\theta$ values at $k$, all in $I_c$. So $|I_c|>\lambda$ by (2), and we choose distinct indices $e^*(k)\in I_c\setminus(U\cup\ran(r^*))$.
\item If $k$ is an index position and $\sigma(k)\notin\dom(r^*)$, we choose distinct indices $e^*(k)$ in the infinite fiber $e^*(\sigma(k))$. They are not in $U$, as $U$ is closed under $\fib$ and $e^*(\sigma(k))\notin U$, and not in $\ran(r^*)$, as $e^*(\sigma(k))\notin\ran(r^*)$.
\end{itemize}
Then $e^*$ is injective and has shape $\sigma$, and since its values at free positions avoid $U$, $\tr_S(e^*)=\tr_S(r^*)$ for every $S\in\Sc$.

For $\xi\in\Xi$ the map $\varphi_\xi=e^*\circ e_\xi^{-1}$ is admissible, as $e^*$ and $e_\xi$ have the same shape. Let $\dot x^*$ be the image of $\dot y$ under the admissible map $e^*\circ e_{\xi_\sigma}^{-1}$. Since $\varphi_\xi=(e^*\circ e_{\xi_\sigma}^{-1})\circ\psi_\xi$, (S3) gives $\bar\varphi_\xi(\dot x_\xi)=\dot x^*$ for every $\xi\in\Xi$: renaming the code of a member into $e^*$ turns the member into $\dot x^*$.

It remains to show that $q\forces R(\dot x^*,\dot x_\eta)$ for every $\eta<\lambda$. Let $\eta<\lambda$ and $S=Z_\eta$. By (a), $\E_S$ is infinite, so there is $\xi\in\Xi\setminus\{\eta\}$ with $\tr_S(e_\xi)=\tr_S(r^*)=\tr_S(e^*)$. Let $\varphi=\varphi_\xi\cup\mathrm{id}_S$, that is, $\varphi(e_\xi(k))=e^*(k)$ for $k<\omega$ and $\varphi(z)=z$ for $z\in S$. By the equality of traces, $e_\xi(k)\in S$ iff $e^*(k)\in S$, and then $e_\xi(k)=e^*(k)$. So $\varphi$ is a well-defined injection, which moves only points outside $S$, onto points outside $S$. It is admissible: it is admissible on $Z_\xi$ and on $S$, and for $x=e_\xi(k)\notin S$ and $y\in S$ we have $\fib(y)\in S$, $\fib(x)=e_\xi(\sigma(k))$ and $\fib(\varphi(x))=e^*(\sigma(k))$, so again by the equality of traces $\fib(x)=\fib(y)$ iff $\fib(\varphi(x))=\fib(\varphi(y))$. Now $\varphi$ agrees with $\varphi_\xi$ on $\supp(\dot x_\xi)$ and with the identity on $\supp(\dot x_\eta)\cup\supp(q)\subseteq S$. By (S2) and (S3), $\bar\varphi(\dot x_\xi)=\dot x^*$, $\bar\varphi(\dot x_\eta)=\dot x_\eta$ and $\bar\varphi(q)=q$. As $\xi\neq\eta$, we have $q\forces R(\dot x_\xi,\dot x_\eta)$, and invariance gives $q\forces R(\dot x^*,\dot x_\eta)$.
\end{proof}

\begin{remark}\label{rem:fresh}
Hypothesis (2) is used only to find fresh indices and fibers. In the proof, a free position of the thread lies either in a fiber of size larger than $\lambda$, or in a fiber that no name of the family uses; such fibers exist when $|K|>\lambda$. This is the reason for the technical assumption of \cite[Def.~2.1(f)]{ShSp15} and \cite[\S9]{FSch25} that $\max C$ many mad families, respectively partitions, are added (Definition~\ref{def:pms} and Section~\ref{sec:borel}): then $|K|=\max C>\lambda$ for every $\lambda<\max C$, while $|C|$ itself may lie in $[\theta,\lambda]$. A fiber of size in $[\theta,\lambda]$ could carry a free position without leaving room for fresh indices.
\end{remark}

For example, for products of Hechler forcings the theorem reads as follows.

\begin{corollary}\label{cor:exclusion-TP}
Let $\bar\mu=\langle\mu_c:c\in K\rangle$ be a family of infinite cardinals, and let $\theta\le\lambda$ be infinite cardinals such that $\theta$ is regular, $\theta>2^{\aleph_0}$, $\mu_c\notin[\theta,\lambda]$ for all $c\in K$, $|K|\notin[\theta,\lambda]$, and $\TP(\theta,\lambda)$ holds. Then $\bbH_{\bar\mu}$ forces that no a.d.\ family of size $\lambda$ is maximal, i.e., it forces $\lambda\notin\spec(\a)$.
\end{corollary}
\begin{proof}
Let $p$ force that $\dot\A$ is an a.d.\ family of infinite subsets of $\omega$ of size $\lambda$, and choose nice names $\dot x_\xi$, $\xi<\lambda$, such that $p$ forces $\dot\A=\{\dot x_\xi:\xi<\lambda\}$ and $\dot x_\xi\neq\dot x_\eta$ for $\xi\neq\eta$. Then the names are pairwise distinct and $p\forces R_{\mathrm{ad}}(\dot x_\xi,\dot x_\eta)$ for $\xi\neq\eta$. By Lemma~\ref{lem:hechler-sym}, Theorem~\ref{thm:copy} applies with $\varkappa=2^{\aleph_0}$, $R=R_{\mathrm{ad}}$ and $q=p$, and gives a nice name $\dot x^*$ that $p$ forces to be infinite and almost disjoint from every member of $\dot\A$. So $p$ forces that $\dot\A$ is not maximal.
\end{proof}

\section{Existence of threads}\label{sec:threads}

If $\theta$ is large compared with the countable powers below it, the $\Delta$-system lemma provides threads whose non-free part is a common root (Section~\ref{subsec:delta}). This fails at $\theta=\nu^+$ for singular $\nu$ of countable cofinality, since $\nu^{\aleph_0}\ge\nu^+$. We show that threads still exist at $\nu^+$ under a pcf hypothesis that follows from a failure of $\SCH$ at $\nu$ (Sections~\ref{subsec:Bd} and~\ref{subsec:trace}), and that under $\GCH$ they need not exist (Section~\ref{subsec:sharp}).

\subsection{Threads from the \texorpdfstring{$\Delta$}{Delta}-system lemma}\label{subsec:delta}
The classical exclusion arguments, \cite[Prop.~3.1]{Bre02} and Case~A in \cite[proof of Thm.~3.1]{ShSp15}, count supports by a $\Delta$-system argument. In our terms they give the following lemma: the thread is the root of a $\Delta$-system of $\theta$ members, and its domain is the set of root positions.

\begin{lemma}\label{lem:delta}
Let $\theta$ be regular with $\mu^{\aleph_0}<\theta$ for all $\mu<\theta$. Then for every set $\hat I$ and every $\E\subseteq{}^\omega\hat I$ with $|\E|\ge\theta$, the pair $(\E,[\hat I]^{\le\aleph_0})$ has a $\theta$-thread. In particular, $\TP(\theta,\lambda)$ holds for every $\lambda\ge\theta$.
\end{lemma}

\begin{proof}
Taking $\mu=2$ shows $\theta>2^{\aleph_0}$. A countable set $R$ is the range of at most $|R|^{\aleph_0}\le2^{\aleph_0}<\theta$ functions on $\omega$, so there is $\E_0\subseteq\E$ of size $\theta$ whose members have pairwise distinct ranges. By the $\Delta$-system lemma \cite[Ch.~II, Thm.~1.6]{Kun80}, which applies to $\theta$ countable sets as $\theta$ is regular and $\mu^{\aleph_0}<\theta$ for all $\mu<\theta$, there are $\E_1\subseteq\E_0$ of size $\theta$ and a countable set $R$ with $\ran(e)\cap\ran(e')=R$ for all distinct $e,e'\in\E_1$. There are at most $2^{\aleph_0}\cdot|R|^{\aleph_0}<\theta$ pairs $(w,r)$ with $w\subseteq\omega$ and $r\colon w\to R$. As $\theta$ is regular, there are $\E_2\subseteq\E_1$ of size $\theta$ and such a pair $(w,r)$ with $\{k:e(k)\in R\}=w$ and $e\restr w=r$ for every $e\in\E_2$. Let $r^*=r$, so that $\dom(r^*)=w$, and let $F=\omega\setminus w$.

Every member of $\E_2$ extends $r^*$, which gives (b). For $e\in\E_2$ we have $e[F]=\ran(e)\setminus R$, so the sets $e[F]$, $e\in\E_2$, are pairwise disjoint. Hence for $k\in F$ the values $e(k)$, $e\in\E_2$, are pairwise distinct, which gives (c). For (a), let $S\subseteq\hat I$ be countable. Each point of $S$ lies in $e[F]$ for at most one $e\in\E_2$, so $S\cap e[F]=\emptyset$ for all but countably many $e\in\E_2$, and each such $e$ satisfies $\tr_S(e)=\tr_S(r^*)$. So $|\E_S|\ge\theta$. Finally, if $|\E|=\theta$, a $\theta$-thread for $(\E,[\hat I]^{\le\aleph_0})$ is a $\theta$-thread for $(\E,\Sc)$ for every family $\Sc$ of countable subsets of $\hat I$, so $\TP(\theta,\lambda)$ holds.
\end{proof}

\subsection{The hypothesis \texorpdfstring{$\Bd(\nu,\lambda)$}{Bd(nu,lambda)}}\label{subsec:Bd}

The thread in Theorem~\ref{thm:trace} is built in $\omega$ steps, with $\theta_n$ many choices in step $n$. A given countable set $S\in\Sc$ rules out only a bounded set of choices in each step, so it determines a function in $\prod_n\theta_n$. Clause (ii) below gives a common bound for these functions, so one sequence of choices works, from some step on, for every $S\in\Sc$. Clause (i) keeps the elementary submodels in the proof smaller than $\nu$.

\begin{definition}\label{def:Bd}
Let $\nu$ be a singular cardinal of countable cofinality and $\lambda\ge\nu$. Then $\Bd(\nu,\lambda)$ says: there is a strictly increasing sequence $\langle\theta_n:n<\omega\rangle$ of regular uncountable cardinals with supremum $\nu$ such that
\begin{enumerate}[(i)]
\item $\theta_n^{\aleph_0}<\nu$ for every $n$, and
\item $(\prod_n\theta_n,<^*)$ is $\lambda^+$-directed, i.e., every family of at most $\lambda$ functions in $\prod_n\theta_n$ is bounded.
\end{enumerate}
\end{definition}

This is only an abbreviation: clause (ii) is a standard statement of pcf theory, and it holds, for instance, if $\prod_n\theta_n$ has a scale mod finite of regular length greater than $\lambda$.

\begin{remark}\label{rem:Bd}
\begin{enumerate}
\item $\Bd(\nu,\lambda)$ implies $\Bd(\nu,\lambda_0)$ for $\nu\le\lambda_0\le\lambda$.
\item $\Bd(\nu,\lambda)$ implies $\lambda<\nu^{\aleph_0}$, since $\prod_n\theta_n$ has size $\nu^{\aleph_0}$ and is unbounded. So $\Bd(\nu,\nu^+)$ implies $\nu^{\aleph_0}>\nu^+$; together with (i), which gives $2^{\aleph_0}<\nu$, this is a failure of $\SCH$ at $\nu$.
\item If $\mu^{\aleph_0}<\nu$ for all $\mu<\nu$, then $\Bd(\nu,\nu)$ holds, witnessed by any strictly increasing sequence of regular uncountable cardinals $\theta_n$ with supremum $\nu$: a family of at most $\nu$ functions in $\prod_n\theta_n$ is the union of subfamilies $\mathcal F_0\subseteq\mathcal F_1\subseteq\cdots$ with $|\mathcal F_m|\le\theta_m$, and it is bounded by $g$ with $g(0)=0$ and $g(n)=\sup\{f(n)+1:f\in\mathcal F_{n-1}\}$ for $n\ge1$. So only $\lambda>\nu$ is a real assumption.
\end{enumerate}
\end{remark}

Conversely, a failure of $\SCH$ gives the hypothesis, at least for $\lambda<\aleph_{\alpha+\omega_1}$. By a standard pcf argument, one chooses an infinite set of the cardinals $\aleph_{\alpha+n}$ that is almost disjoint from the countably many pcf generators below $\lambda^+$ (Fact~\ref{fact:pcf}).

\begin{proposition}\label{prop:pcf}
Let $\alpha$ be an ordinal and $\nu=\aleph_{\alpha+\omega}$ with $\aleph_{\alpha+1}^{\aleph_0}<\nu$, and let $\lambda$ be a cardinal with $\nu\le\lambda<\nu^{\aleph_0}$ and $\lambda<\aleph_{\alpha+\omega_1}$. Then $\Bd(\nu,\lambda)$ holds. In particular, if $2^{\aleph_0}<\aleph_\omega$ and $\aleph_\omega^{\aleph_0}=\aleph_{\omega+\beta+1}$ with $1\le\beta<\omega_1$, then $\Bd(\aleph_\omega,\aleph_{\omega+\beta})$ holds.
\end{proposition}
\begin{proof}
Let $A=\{\aleph_{\alpha+n}:1\le n<\omega\}$, a progressive set of regular cardinals, and write $J_{<\mu}$ and $J_{\le\mu}$ for $J_{<\mu}[A]$ and $J_{\le\mu}[A]$. By Hausdorff's formula, $\aleph_{\alpha+n}^{\aleph_0}=\aleph_{\alpha+n}\cdot\aleph_{\alpha+1}^{\aleph_0}<\nu$ for $1\le n<\omega$.

First we show that $J_{\le\nu}$ is the ideal of finite subsets of $A$. A finite $b\subseteq A$ carries only principal ultrafilters, so $\pcf(b)=b\subseteq\nu^+$. Let $b\subseteq A$ be infinite and $D$ a nonprincipal ultrafilter on $b$. For every $n$, the set of $a\in b$ with $a>\aleph_{\alpha+n}$ belongs to $D$, and on these coordinates the pointwise supremum of at most $\aleph_{\alpha+n}$ functions in $\prod b$ is again in $\prod b$. So every set of at most $\aleph_{\alpha+n}$ elements of $\prod b/D$ is bounded, and the regular cardinal $\cf(\prod b/D)$ is larger than every $\aleph_{\alpha+n}$. As $\nu$ is singular, $\cf(\prod b/D)\ge\nu^+$, so $b\notin J_{\le\nu}$.

By Fact~\ref{fact:pcf}(3) applied to $\lambda^+$, every member of $J_{\le\lambda}$ is contained in a finite union of sets $b_\mu$ with $\mu\in\pcf(A)$ and $\mu\le\lambda$. If $\mu\le\nu$, then $b_\mu\in J_{\le\mu}\subseteq J_{\le\nu}$, so $b_\mu$ is finite. The other $\mu$ lie in $(\nu,\lambda]$, which contains only countably many cardinals as $\lambda<\aleph_{\alpha+\omega_1}$. So, as $A$ is countable, there is an increasing sequence $\langle c^j:j<\omega\rangle$ of members of $J_{\le\lambda}$ such that every $b\in J_{\le\lambda}$ is contained in $c^j$ for some $j$. By Fact~\ref{fact:pcf}(5), $\max\pcf(A)=\nu^{\aleph_0}>\lambda$, so $A\notin J_{\le\lambda}$, and hence $A\setminus c^j$ is infinite for every $j$. Choose pairwise distinct $a_j\in A\setminus c^j$, $j<\omega$, and let $B=\{a_j:j<\omega\}$. As $B\cap c^j\subseteq\{a_i:i<j\}$, the set $B$ has finite intersection with every member of $J_{\le\lambda}$; that is, $J_{\le\lambda}[B]=J_{\le\lambda}\cap\mathcal P(B)$ is the ideal of finite subsets of $B$.

Let $\langle\theta_n:n<\omega\rangle$ be the increasing enumeration of $B$. Clause (i) of Definition~\ref{def:Bd} holds by the first paragraph. By Fact~\ref{fact:pcf}(1) for the progressive set $B$, $\prod B/J_{\le\lambda}[B]$ is $\lambda^+$-directed; as $J_{\le\lambda}[B]$ is the ideal of finite subsets of $B$, this is clause (ii).

The last sentence is the case $\alpha=0$, $\lambda=\aleph_{\omega+\beta}$, as $\aleph_1^{\aleph_0}=2^{\aleph_0}$.
\end{proof}

\subsection{Threads under \texorpdfstring{$\Bd(\nu,\lambda)$}{Bd(nu,lambda)}}\label{subsec:trace}

\begin{theorem}[Threads at $\nu^+$]\label{thm:trace}
Assume $\Bd(\nu,\lambda)$. Let $\hat I$ be a set, $\E\subseteq{}^\omega\hat I$ with $|\E|=\nu^+$, and $\Sc$ a family of at most $\lambda$ countable subsets of $\hat I$. Then $(\E,\Sc)$ has a $\nu^+$-thread $r^*$. Moreover:
\begin{enumerate}
\item $|\E_S|=\nu^+$ for every $S\in\Sc$;
\item for every finite $a\subseteq\dom(r^*)$ there are $\nu^+$ many $e\in\E$ with $r^*\restr a\subseteq e$;
\item if $|\hat I|\le\nu$, then $\dom(r^*)=\omega$.
\end{enumerate}
In particular, if $\lambda\ge\nu^+$, then $\Bd(\nu,\lambda)$ implies $\TP(\nu^+,\lambda)$.
\end{theorem}

The proof analyses sequences of ordinals by elementary submodels, as in \cite[Claim~7.0(0)]{Sh620}, the tool also used in \cite[proof of Thm.~3.1, $(\ast)_2$]{ShSp15}. One such analysis sorts the positions into three kinds: roots, positions with pairwise new values, and positions whose values are only known to be cofinal below an ordinal of uncountable cofinality. We iterate the analysis along a tree, with models of increasing size, so that along a branch every position eventually becomes a root or keeps an ordinal of cofinality at least $\nu^+$. The hypothesis $\Bd(\nu,\lambda)$ is used once, to choose a branch that eventually avoids each set in $\Sc$.

Until the end of the proof of Theorem~\ref{thm:trace} we fix $\nu$, $\lambda$ and $\langle\theta_n:n<\omega\rangle$ witnessing $\Bd(\nu,\lambda)$, and $\hat I$, $\E$ and $\Sc$ as in the theorem. Let $\kappa_n=\theta_n^{\aleph_0}$; then $\theta_n\le\kappa_n\le\kappa_{n+1}$, $\kappa_n^{\aleph_0}=\kappa_n$, and $\kappa_n<\nu$ by clause (i) of Definition~\ref{def:Bd}. A bijection of $\hat I$ onto an ordinal transports $\E$, $\Sc$, threads and clauses (1)--(3), so we may assume that $\hat I=\rho$ is an ordinal. Fix a regular cardinal $\chi>2^{|\rho|}$; then every set of countable sequences of ordinals $\le\rho$ belongs to $H(\chi)$, and $H(\chi)$ computes its cardinality correctly.

\begin{definition}\label{def:frame}
\begin{enumerate}
\item A \emph{frame} is a triple $\varphi=(w,r,\bar\beta)$ with $w\subseteq\omega$, $r\colon w\to\rho$, and $\bar\beta=\langle\beta_k:k\in\omega\setminus w\rangle$ a sequence of ordinals $\beta_k\le\rho$ of uncountable cofinality.
\item $Y(\varphi)=\{e\in\E:r\subseteq e\text{ and }e(k)<\beta_k\text{ for all }k\notin w\}$, and for $\bar\gamma\in\prod_{k\notin w}\beta_k$, $Y(\varphi,\bar\gamma)=\{e\in Y(\varphi):\gamma_k<e(k)\text{ for all }k\notin w\}$. The frame $\varphi$ is \emph{uniform} if $|Y(\varphi,\bar\gamma)|=\nu^+$ for every $\bar\gamma\in\prod_{k\notin w}\beta_k$.
\item For a cardinal $\kappa$ with $\kappa^{\aleph_0}=\kappa$, a \emph{$\kappa$-good model} is an $N\prec(H(\chi),\in)$ with $|N|=\kappa$, $\kappa+1\subseteq N$, ${}^\omega N\subseteq N$ and $\E,\rho\in N$.
\item For a $\kappa$-good $N$ and $e\in\E$, the \emph{$N$-type} of $e$ is $\varphi_N(e)=(w,r,\bar\beta)$ with $w=\{k:e(k)\in N\}$, $r=e\restr w$ and $\beta_k=\min(N\cap(\rho+1)\setminus e(k))$ for $k\notin w$. So $r\cup\bar\beta$ is the projection of $e$ onto $N\cap(\rho+1)$ in the sense of \cite[\S2]{AM10}, and $w$ is the set of positions at which it agrees with $e$.
\end{enumerate}
\end{definition}

Models of this kind are used in the proof of \cite[Claim~7.0(0)]{Sh620}. If $\kappa^{\aleph_0}=\kappa$, every element of $H(\chi)$ belongs to some $\kappa$-good model: let $N$ be the union of an increasing chain $\langle N_\xi:\xi<\omega_1\rangle$ of elementary submodels of $H(\chi)$ of size $\kappa$ such that $N_0$ contains $\kappa+1$, $\E$, $\rho$ and the given element, and ${}^\omega N_\xi\subseteq N_{\xi+1}$; this is possible as $\kappa^{\aleph_0}=\kappa$. Then $|N|=\kappa$, and every countable subset of $N$ is contained in some $N_\xi$, so ${}^\omega N\subseteq N$.

A uniform frame describes $\nu^+$ members that agree on $w$ and are unbounded below $\beta_k$ at every other position. The next lemma is the one-step analysis of \cite[Claim~7.0(0)]{Sh620}, with a pigeonhole argument over the types in $N$.

\begin{lemma}\label{lem:types}
Let $\kappa\le\nu$ with $\kappa^{\aleph_0}=\kappa$, and let $N$ be $\kappa$-good.
\begin{enumerate}
\item For every $e\in\E$, $\varphi_N(e)$ is a frame in $N$, and $\cf(\beta_k)>\kappa$ for all $k\notin w$.
\item If $X\subseteq\E$ has size $\nu^+$, then some frame is the $N$-type of $\nu^+$ members of $X$.
\item If $\nu^+$ members of $\E$ have $N$-type $\varphi$, then $\varphi$ is uniform.
\end{enumerate}
\end{lemma}
\begin{proof}
For (1), let $e\in\E$ and $\varphi_N(e)=(w,r,\bar\beta)$. As $\omega\subseteq N$ and ${}^\omega N\subseteq N$, every function from a subset of $\omega$ to $N$ belongs to $N$; so $\varphi_N(e)\in N$ once we know that each $\beta_k$ is defined. Let $k\notin w$, so $e(k)\notin N$. As $\rho\in N$ and $e(k)<\rho$, $\beta_k$ is defined. If $\beta_k=\xi+1$, then $\xi\in N$ and $e(k)\le\xi<\beta_k$, contradicting the minimality of $\beta_k$. So $\beta_k$ is a limit ordinal. Suppose that $\cf(\beta_k)\le\kappa$. By elementarity there is a cofinal map $h\colon\cf(\beta_k)\to\beta_k$ in $N$, and as $\cf(\beta_k)\subseteq\kappa+1\subseteq N$, all values of $h$ lie in $N$. One of them lies in $[e(k),\beta_k)$, again contradicting the minimality of $\beta_k$. So $\cf(\beta_k)>\kappa\ge\aleph_1$, and $\varphi_N(e)$ is a frame.

For (2), the $N$-types are elements of $N$ by (1), so there are at most $|N|=\kappa<\nu^+$ of them; as $\nu^+$ is regular, one of them is the $N$-type of $\nu^+$ members of $X$.

For (3), let $\varphi=(w,r,\bar\beta)$ and $X=\{e\in\E:\varphi_N(e)=\varphi\}$; so $|X|=\nu^+$, and $\varphi\in N$ by (1). We first show that $X\subseteq Y(\varphi,\bar\gamma)$ for every $\bar\gamma\in N\cap\prod_{k\notin w}\beta_k$. Let $e\in X$. Then $r\subseteq e$ and $e(k)<\beta_k$ for $k\notin w$. For $k\notin w$ we have $\gamma_k\in N\cap\beta_k$, so $\gamma_k<e(k)$ by the minimality of $\beta_k$. Now let $\Gamma$ be the set of all $\bar\gamma\in\prod_{k\notin w}\beta_k$ with $|Y(\varphi,\bar\gamma)|<|\E|$. It is definable in $H(\chi)$ from $\varphi$ and $\E$, so if it were nonempty, it would have a member in $N$ by elementarity. This is impossible, as $|Y(\varphi,\bar\gamma)|\ge|X|=|\E|$ for $\bar\gamma\in N$. So $\Gamma=\emptyset$, that is, $\varphi$ is uniform.
\end{proof}

To make the branch avoid a given countable set, the successors of a node must not share new roots.

\begin{lemma}\label{lem:split}
Let $\varphi=(w,r,\bar\beta)$ be uniform, $\kappa\le\nu$ with $\kappa^{\aleph_0}=\kappa$, $N$ a $\kappa$-good model with $\varphi\in N$, and $\theta\le\kappa$ regular uncountable with $\theta\le\cf(\beta_k)$ for all $k\notin w$. Then there are frames $\varphi_i=(w^i,r^i,\bar\beta^i)$, $i<\theta$, such that
\begin{enumerate}
\item each $\varphi_i$ is uniform and $\cf(\beta^i_k)>\kappa$ for $k\notin w^i$;
\item $w\subseteq w^i$, $r\subseteq r^i$ and $\beta^i_k\le\beta_k$ for $k\notin w^i$; hence $Y(\varphi_i)\subseteq Y(\varphi)$;
\item the sets of new roots $r^i[w^i\setminus w]$, $i<\theta$, are pairwise disjoint.
\end{enumerate}
\end{lemma}
\begin{proof}
We choose the frames $\varphi_i$, together with members $e_i\in Y(\varphi)$ of $N$-type $\varphi_i$, by recursion on $i<\theta$. Suppose that they have been chosen for all $j<i$, and let $D_i=\bigcup_{j<i}r^j[w^j\setminus w]$ be the set of new roots chosen so far. Each frame has countably many new roots, so $|D_i|\le|i|\cdot\aleph_0<\theta$. For $k\notin w$ let $\gamma^i_k=\sup\{\delta+1:\delta\in D_i\cap\beta_k\}$; as $|D_i|<\theta\le\cf(\beta_k)$, we have $\gamma^i_k<\beta_k$. As $\varphi$ is uniform, $|Y(\varphi,\bar\gamma^i)|=\nu^+$, and by Lemma~\ref{lem:types}(2) some frame $\varphi_i=(w^i,r^i,\bar\beta^i)$ is the $N$-type of $\nu^+$ members of $Y(\varphi,\bar\gamma^i)$. Fix some $e_i\in Y(\varphi,\bar\gamma^i)$ of $N$-type $\varphi_i$.

Clause (1) holds by Lemma~\ref{lem:types}(1),(3). For (2), let $k\in w$. As $\varphi\in N$, $e_i(k)=r(k)\in N$, so $k\in w^i$ and $r^i(k)=r(k)$. If $k\notin w^i$, then $k\notin w$ and $e_i(k)<\beta_k\in N$, so $\beta^i_k\le\beta_k$ by the minimality of $\beta^i_k$. Now let $e\in Y(\varphi_i)$. Then $r\subseteq r^i\subseteq e$, and for $k\notin w$, either $k\in w^i$ and $e(k)=e_i(k)<\beta_k$, or $k\notin w^i$ and $e(k)<\beta^i_k\le\beta_k$; so $e\in Y(\varphi)$. For (3), let $j<i$ and $\delta=r^i(k)$ with $k\in w^i\setminus w$. Then $\delta=e_i(k)$, and $\gamma^i_k<\delta<\beta_k$ as $e_i\in Y(\varphi,\bar\gamma^i)$. If $\delta$ were a new root of $\varphi_j$, at any position, then $\delta\in D_i\cap\beta_k$ and hence $\delta<\gamma^i_k$, a contradiction.
\end{proof}

\begin{proof}[Proof of Theorem~\ref{thm:trace}]
We build a tree of uniform frames with Lemma~\ref{lem:split}, choose a branch with $\Bd(\nu,\lambda)$, and read off the thread along the branch. Let $T_n=\prod_{i<n}\theta_i$ and $T=\bigcup_nT_n$; so $T_0=\{\emptyset\}$, and $|T_n|=\theta_{n-1}<\theta_n$ for $n\ge1$. By recursion on the length of $t\in T$ we choose frames $\varphi_t=(w_t,r_t,\bar\beta^t)$ such that
\begin{enumerate}[(T1)]
\item $\varphi_t$ is uniform, and $\cf(\beta^t_k)>\kappa_n$ for all $k\notin w_t$, where $n$ is the length of $t$;
\item if $s\subseteq t$, then $w_s\subseteq w_t$, $r_s\subseteq r_t$, and $\beta^t_k\le\beta^s_k$ for all $k\notin w_t$;
\item for $t\in T_n$, the sets $r_{t^\frown i}[w_{t^\frown i}\setminus w_t]$, $i<\theta_n$, of new roots are pairwise disjoint.
\end{enumerate}
For the root, let $N$ be a $\kappa_0$-good model. By Lemma~\ref{lem:types}(2) with $X=\E$, some frame $\varphi_\emptyset$ is the $N$-type of $\nu^+$ members of $\E$, and it satisfies (T1) by Lemma~\ref{lem:types}(1),(3). Now let $t\in T_n$, and suppose that $\varphi_t$ has been chosen. By (T1), $\cf(\beta^t_k)>\kappa_n\ge\theta_n$ for $k\notin w_t$. Let $N_t$ be a $\kappa_{n+1}$-good model with $\varphi_t\in N_t$, and let $\varphi_{t^\frown i}$, $i<\theta_n$, be the frames given by Lemma~\ref{lem:split} for $\varphi_t$, $N_t$, $\kappa=\kappa_{n+1}$ and $\theta=\theta_n$. Then (T1) and (T3) are clauses (1) and (3) of the lemma, and (T2) follows from its clause (2) and (T2) for $t$.

Next we choose the branch. For a countable set $S\subseteq\rho$ and $t\in T_n$ let $\mathrm{Bad}_S(t)$ be the set of $i<\theta_n$ such that $S$ meets $r_{t^\frown i}[w_{t^\frown i}\setminus w_t]$. By (T3), each point of $S$ is a new root of at most one successor of $t$, so $\mathrm{Bad}_S(t)$ is countable. Let
\[
\varepsilon_S(n)=\sup\{i+1:i\in\mathrm{Bad}_S(t)\text{ for some }t\in T_n\}.
\]
This is the supremum of at most $|T_n|\cdot\aleph_0<\theta_n$ ordinals below the regular cardinal $\theta_n$, so $\varepsilon_S\in\prod_n\theta_n$. As $|\Sc|\le\lambda$, clause (ii) of $\Bd(\nu,\lambda)$ gives $g\in\prod_n\theta_n$ with $\varepsilon_S<^*g$ for every $S\in\Sc$; this is the only use of clause (ii). Let $t_n=g\restr n$ and $\varphi_n=\varphi_{t_n}=(w_n,r_n,\bar\beta^n)$. By (T2) the sets $w_n$ and the functions $r_n$ increase with $n$. Let $r^*=\bigcup_nr_n$, a function from $\bigcup_nw_n$ to $\rho$, and let $F=\omega\setminus\dom(r^*)$.

For (b) and (2), let $a\subseteq\dom(r^*)$ be finite, and choose $n$ with $a\subseteq w_n$. Every $e\in Y(\varphi_n)$ extends $r_n\supseteq r^*\restr a$, and $|Y(\varphi_n)|=\nu^+$ as $\varphi_n$ is uniform.

For (a) and (1), let $S\in\Sc$, and fix $n_0$ with $\varepsilon_S(n)<g(n)$ for all $n\ge n_0$. For $n\ge n_0$ we have $g(n)\notin\mathrm{Bad}_S(t_n)$, and as $t_{n+1}=t_n{}^\frown g(n)$, this says that $S$ does not meet $r_{n+1}[w_{n+1}\setminus w_n]$. If $k\in\dom(r^*)\setminus w_{n_0}$, then $k\in w_{n+1}\setminus w_n$ for some $n\ge n_0$, so $r^*(k)=r_{n+1}(k)\notin S$. Hence $\tr_S(r^*)=\tr_S(r_{n_0})$. For $k\notin w_{n_0}$ let $\gamma_k=\sup(S\cap\beta^{n_0}_k)$; as $S$ is countable and $\cf(\beta^{n_0}_k)$ is uncountable, $\gamma_k<\beta^{n_0}_k$. By uniformity, $|Y(\varphi_{n_0},\bar\gamma)|=\nu^+$. Every $e\in Y(\varphi_{n_0},\bar\gamma)$ extends $r_{n_0}$, and for $k\notin w_{n_0}$ it satisfies $\gamma_k<e(k)<\beta^{n_0}_k$, hence $e(k)\notin S$. So $\tr_S(e)=\tr_S(r_{n_0})=\tr_S(r^*)$, that is, $Y(\varphi_{n_0},\bar\gamma)\subseteq\E_S$, and $|\E_S|=\nu^+$.

For (c) and (3), let $k\in F$ and let $a\subseteq\dom(r^*)$ be finite. As $k\notin w_n$ for all $n$, the ordinals $\beta^n_k$ are defined for all $n$, and by (T2) they decrease weakly. So there are $n_1$ with $a\subseteq w_{n_1}$ and an ordinal $\beta$ with $\beta^n_k=\beta$ for all $n\ge n_1$. By (T1), $\cf(\beta)>\kappa_n\ge\theta_n$ for all $n\ge n_1$, so $\cf(\beta)\ge\nu$, and as $\nu$ is singular, $\cf(\beta)\ge\nu^+$. Given $\gamma<\beta$, uniformity of $\varphi_{n_1}$, applied to the sequence with entry $\gamma$ at $k$ and $0$ elsewhere, gives $e\in Y(\varphi_{n_1})$ with $\gamma<e(k)<\beta$. So the members of $Y(\varphi_{n_1})$, which all extend $r^*\restr a$, take at least $\cf(\beta)\ge\nu^+$ values at $k$. This proves (c), and it shows that $|\rho|\ge\nu^+$ if $F\neq\emptyset$, which gives (3). The last sentence of the theorem restates the first one for all $\hat I$, $\E$ and $\Sc$.
\end{proof}

\begin{remark}\label{rem:compare-Sh620}
In \cite[$(\ast)_2$]{ShSp15} the analysis of \cite[Claim~7.0(0)]{Sh620} is applied once. At a position of the third kind above, the values are then cofinal below an ordinal $\beta^*(i)$ of which one only knows $\cf(\beta^*(i))>\aleph_1$, so there may be fewer than $\nu^+$ many of them. We iterate the analysis, with models whose sizes increase to $\nu$. Along our branch such a position either becomes a root, or its ordinal ends up with cofinality at least $\nu^+$; then there are at least $\nu^+$ many values, and the position is free in the sense of Definition~\ref{def:thread}(c). Trees and chains of models with decreasing $N$-types occur in \cite[proofs of 7.0(4), 7.4(2), 7.4A]{Sh620}; what we add are the disjoint new roots and the choice of the branch by $\Bd(\nu,\lambda)$.
\end{remark}

\subsection{Sharpness}\label{subsec:sharp}
Threads cannot exist if the given countable sets are cofinal: a thread has to escape every one of them.

\begin{proposition}\label{prop:sharp}
Let $\nu$ be an infinite cardinal, $\E\subseteq{}^\omega\nu$, and $\Sc\subseteq[\nu]^{\aleph_0}$ cofinal in $([\nu]^{\aleph_0},\subseteq)$. Then $(\E,\Sc)$ has no $\nu^+$-thread. Consequently:
\begin{enumerate}
\item if $\cf\nu=\omega$ and $\TP(\nu^+,\lambda)$ holds, then $\lambda<\cf([\nu]^{\aleph_0})$;
\item if $2^{\aleph_0}<\aleph_\omega$, the following are equivalent: (i) $\Bd(\aleph_\omega,\aleph_{\omega+1})$; (ii) $\TP(\aleph_{\omega+1},\aleph_{\omega+1})$; (iii) $\aleph_\omega^{\aleph_0}>\aleph_{\omega+1}$.
\end{enumerate}
In particular, under $\GCH$, $\TP(\nu^+,\nu^+)$ fails for every singular $\nu$ of countable cofinality.
\end{proposition}
\begin{proof}
Suppose that $r^*$ is a $\nu^+$-thread for $(\E,\Sc)$, and let $F=\omega\setminus\dom(r^*)$. If $k\in F$, then by (c) with $a=\emptyset$ the members of $\E$ take at least $\nu^+$ values in $\nu$ at $k$, which is impossible. So $F=\emptyset$, and $r^*\colon\omega\to\nu$. As $\Sc$ is cofinal and $\nu$ is infinite, some $S\in\Sc$ contains the countable set $\ran(r^*)$, and then $\tr_S(r^*)=r^*$. If $e\in\E_S$, then $\tr_S(e)=r^*$, so $e$ extends the total function $r^*$, and $e=r^*$. Hence $|\E_S|\le1$, contradicting (a).

For (1), suppose that $\cf\nu=\omega$ and $\lambda\ge\cf([\nu]^{\aleph_0})$. Fix a cofinal $\Sc\subseteq[\nu]^{\aleph_0}$ of size at most $\lambda$. By the first part, $(\E,\Sc)$ has no $\nu^+$-thread for any $\E\subseteq{}^\omega\nu$ of size $\nu^+$, and such $\E$ exist, as $\nu^{\aleph_0}>\nu$ by K\"onig's theorem. So $\TP(\nu^+,\lambda)$ fails.

For (2), (i) implies (ii) by Theorem~\ref{thm:trace}. If (ii) holds, then (1) gives $\aleph_{\omega+1}<\cf([\aleph_\omega]^{\aleph_0})\le\aleph_\omega^{\aleph_0}$, which is (iii). If (iii) holds, then Proposition~\ref{prop:pcf} with $\alpha=0$ and $\lambda=\aleph_{\omega+1}$ gives (i), as $\aleph_1^{\aleph_0}=2^{\aleph_0}<\aleph_\omega$.

Finally, under $\GCH$ we have $\cf([\nu]^{\aleph_0})\le\nu^{\aleph_0}=\nu^+$ for every singular $\nu$ of countable cofinality, so $\TP(\nu^+,\nu^+)$ fails by (1).
\end{proof}

\section{The mad spectrum without SCH}\label{sec:mad}

We now combine the General Isomorphic Names Theorem with the two sources of threads. Clause (i) below is the classical exclusion argument; clause (ii) is where a failure of $\SCH$ enters.

\begin{theorem}\label{thm:exclusion}
Let $\bar\mu=\langle\mu_c:c\in K\rangle$ be a family of infinite cardinals and $\theta\le\lambda$ infinite cardinals such that $\theta$ is regular, $\theta>2^{\aleph_0}$, $\mu_c\notin[\theta,\lambda]$ for all $c\in K$, $|K|\notin[\theta,\lambda]$, and
\begin{enumerate}[(i)]
\item $\mu^{\aleph_0}<\theta$ for all $\mu<\theta$, or
\item $\theta=\nu^+$ and $\Bd(\nu,\lambda)$ holds.
\end{enumerate}
Then $\bbH_{\bar\mu}$ forces that no a.d.\ family of size $\lambda$ is maximal, i.e., it forces $\lambda\notin\spec(\a)$.
\end{theorem}
\begin{proof}
By Lemma~\ref{lem:delta} in case (i) and by Theorem~\ref{thm:trace} in case (ii), $\TP(\theta,\lambda)$ holds, so Corollary~\ref{cor:exclusion-TP} applies.
\end{proof}

\subsection{The one-factor model}
Adding a single mad family of size $\aleph_\omega$ already omits every cardinal between $\aleph_\omega$ and $\c$ below $\aleph_{\omega_1}$, provided $\SCH$ fails at $\aleph_\omega$.

\begin{theorem}\label{thm:onefactor}
Assume $2^{\aleph_0}<\aleph_\omega$. In the extension by $\bbH_{\aleph_\omega}$:
\begin{enumerate}
\item $\c=(\aleph_\omega^{\aleph_0})^V$, and $\aleph_\omega,\c\in\spec(\a)$;
\item no $\lambda$ with $(2^{\aleph_0})^V<\lambda<\aleph_\omega$ is in $\spec(\a)$;
\item no $\lambda$ with $\aleph_\omega<\lambda<\min(\c,\aleph_{\omega_1})$ is in $\spec(\a)$ (such $\lambda$ exist iff $\SCH$ fails at $\aleph_\omega$ in $V$);
\item $\aleph_{\omega+1}\in\spec(\a)$ if and only if $(\aleph_\omega^{\aleph_0})^V=\aleph_{\omega+1}$.
\end{enumerate}
\end{theorem}
\begin{proof}
(1) follows from Fact~\ref{fact:product}, as $\c\in\spec(\a)$ in $\ZFC$; (2) from Theorem~\ref{thm:exclusion}(i) with $\theta=(2^{\aleph_0})^+$; (3) from Theorem~\ref{thm:exclusion}(ii) with $\theta=\aleph_{\omega+1}$ and Proposition~\ref{prop:pcf}; and (4) from (1) and (3).
\end{proof}

\begin{theorem}[Theorem~\ref{thmA}]\label{thm:mainA}
Assume $\CH$ and $\aleph_\omega^{\aleph_0}=\aleph_{\omega+\alpha+1}$ for some $\alpha<\omega_1$. Then $\bbH_{\aleph_\omega}$ forces $\spec(\a)=\{\aleph_1,\aleph_\omega,\aleph_{\omega+\alpha+1}\}$.
\end{theorem}
\begin{proof}
This follows from Theorem~\ref{thm:onefactor} and Corollary~\ref{cor:aleph1}, since $2^{\aleph_0}=\aleph_1$ and $\c<\aleph_{\omega_1}$.
\end{proof}

\begin{corollary}\label{cor:con}
If $\ZFC$ plus the existence of a measurable cardinal $\kappa$ with $o(\kappa)=\kappa^{++}$ is consistent, then so is $\ZFC+\spec(\a)=\{\aleph_1,\aleph_\omega,\aleph_{\omega+2}\}$.
\end{corollary}
\begin{proof}
By Fact~\ref{fact:LC}(1) there is a model of $\CH$ and $\aleph_\omega^{\aleph_0}=\aleph_{\omega+2}$, and Theorem~\ref{thm:mainA} applies there with $\alpha=1$.
\end{proof}

\subsection{The product of Shelah and Spinas}\label{subsec:shsp-forcings}
Shelah and Spinas \cite{ShSp15} use two forcings: a product of Hechler forcings, which adds mad families of all sizes in a given set $C$, and this product followed by an iteration of small forcings, which removes the mad families of size less than $\min C$ (Section~\ref{subsec:PC}). The product is of the form $\bbH_{\bar\mu}$ (Definition~\ref{def:pms}).

\begin{definition}[{\cite[Defs.~2.1, 2.6]{ShSp15}}]\label{def:pms}
A \emph{potential mad spectrum} is a set $C$ of cardinals with $\min C\ge\aleph_1$ such that $\max C$ exists, $(\max C)^{\aleph_0}=\max C$, and every singular $\mu$ with $\mu=\sup(C\cap\mu)$ belongs to $C$. The \emph{product} $\QQ_C$ is $\bbH_{\bar\mu_C}$, where the family $\bar\mu_C$ lists every element of $C$ below $\max C$ once and $\max C$ exactly $\max C$ times.
\end{definition}

The factors of $\QQ_C$ have sizes in $C$, and there are $\max C$ many of them. So for a cardinal $\lambda\notin C$ with $\lambda<\max C$, Theorem~\ref{thm:exclusion} applies to $\QQ_C$ with every regular $\theta$ such that $2^{\aleph_0}<\theta\le\lambda$, $C\cap[\theta,\lambda]=\emptyset$, and clause (i) or (ii) of the theorem holds. Under $\GCH$ clause (ii) is never available at $\lambda=\nu^+$ (Remark~\ref{rem:Bd}(2)). This is exactly the case of the argument of \cite{ShSp15} discussed in Section~\ref{sec:shsp}. If $\SCH$ fails at $\aleph_\omega$, clause (ii) is available at $\aleph_{\omega+1}$, and the product realizes every potential mad spectrum up to $\aleph_{\omega+2}$ with minimum $\aleph_1$.

\begin{corollary}\label{cor:QC-spec}
Assume $\CH$ and $\aleph_\omega^{\aleph_0}=\aleph_{\omega+2}$, and let $C$ be a potential mad spectrum with $\min C=\aleph_1$ and $\max C=\aleph_{\omega+2}$. Then $\QQ_C$ forces $\spec(\a)=C$.
\end{corollary}
\begin{proof}
Fact~\ref{fact:product}(3),(4) give $C\subseteq\spec(\a)\subseteq[\aleph_1,\aleph_{\omega+2}]$. By $\CH$ and Hausdorff's formula $\aleph_n^{\aleph_0}=\aleph_n$ for $1\le n<\omega$, so Theorem~\ref{thm:exclusion}(i) with $\theta=\aleph_m$ excludes each $\aleph_m\notin C$, $2\le m<\omega$. If $\aleph_\omega\notin C$, then $C\cap\aleph_\omega\subseteq\aleph_{j+1}$ for some $1\le j<\omega$, since $C$ is closed under singular limits, and clause (i) with $\theta=\aleph_{j+1}$ excludes $\aleph_\omega$, and $\aleph_{\omega+1}$ if $\aleph_{\omega+1}\notin C$. If $\aleph_\omega\in C\not\ni\aleph_{\omega+1}$, clause (ii) with $\theta=\aleph_{\omega+1}$ excludes $\aleph_{\omega+1}$, with $\Bd(\aleph_\omega,\aleph_{\omega+1})$ from Proposition~\ref{prop:pcf}.
\end{proof}

\subsection{The iteration of Shelah and Spinas}\label{subsec:PC}
To make $\a$ larger than $\aleph_1$, Shelah and Spinas follow $\QQ_C$ by an iteration of length $\min C$ which adds, for every infinite a.d.\ family of size less than $\min C$, an infinite set almost disjoint from all its members \cite[Thm.~4.1]{ShSp15}. In this context two things change: a name for a real now depends on fewer than $\min C$ coordinates, not on countably many, and an isomorphism between complete suborders has to map each forcing of the iteration onto another one, while these forcings themselves depend on earlier coordinates. The method still applies, with one additional lemma (Lemma~\ref{lem:determinacy}). Both changes could be built into Definition~\ref{def:symsys}, with supports of size less than $\min C$ and admissible maps that respect these dependencies, so that Theorem~\ref{thm:copy} would cover the iteration directly. We have not done so, since everything else in this paper needs only the simpler definition, which is easier to follow.

\begin{definition}[{\cite[proof of Thm.~4.1, (A)--(K)]{ShSp15}}]\label{def:PC}
Let $C$ be a potential mad spectrum, $\vartheta=\min C$ and $\Theta=\max C$, and assume $\vartheta^{<\vartheta}=\vartheta$ and $\Theta^{<\vartheta}=\Theta$. The \emph{iteration} $\PP_C$ is a finite support iteration $\langle\PP_\alpha,\dot\QQ_\beta:\alpha\le\vartheta,\ \beta<\vartheta\rangle$ with $\dot\QQ_0=\QQ_C$. For $1\le\beta<\vartheta$, $\dot\QQ_\beta$ is the finite support product of forcings $\dot\QQ_{\beta,\varepsilon}$, $\varepsilon<\Theta$. Each $\dot\QQ_{\beta,\varepsilon}$ is a nice name for a Knaster forcing on an ordinal below $\vartheta$ which depends on fewer than $\vartheta$ earlier coordinates, and every such name occurs $\Theta$ times among the $\dot\QQ_{\beta,\varepsilon}$, $\varepsilon<\Theta$; so $\dot\QQ_\beta$ is the product of $\Theta$ copies of each such forcing.
\end{definition}

The \emph{coordinates} of $\PP_C$ are the indices of $\QQ_C$ and the pairs $(\beta,\varepsilon)$ with $1\le\beta<\vartheta$ and $\varepsilon<\Theta$; the \emph{stage} of $(\beta,\varepsilon)$ is $\beta$. For $x=(\beta,\varepsilon)$ let $X_x$ be the set of coordinates on which $\dot\QQ_x$ depends. A set $X$ of coordinates is \emph{closed} if $|X|<\vartheta$ and $X_x\subseteq X$ for every $x\in X$. Without loss of generality every $X_x$ is closed, as in \cite[(H)]{ShSp15}: by recursion on the stage, add $X_y$ to $X_x$ for every $y\in X_x$ of positive stage; as $\vartheta$ is regular, $X_x$ still has size less than $\vartheta$. For closed $X$, the forcings at the coordinates in $X$ form a forcing $\PP_X$.

\begin{fact}[{\cite[proof of Thm.~4.1]{ShSp15}}]\label{fact:PC}
\begin{enumerate}
\item $\PP_C$ is Knaster, has size $\Theta$, and forces $\c=\Theta$.
\item For closed $X$, $\PP_X\cs\PP_C$, and $\PP_X$ has a dense subset of size less than $\vartheta$. Every nice name for a subset of $\omega$ is a $\PP_X$-name for some closed $X$.
\item $\PP_C$ forces that each family $\A_c$ added by $\QQ_C$ is mad, and that there is no mad family of size $\mu$ with $\aleph_0\le\mu<\vartheta$. So $\PP_C$ forces $C\subseteq\spec(\a)\subseteq[\vartheta,\Theta]$.
\end{enumerate}
\end{fact}

Two points are left implicit in \cite{ShSp15}: the names $\dot\QQ_{\beta,\varepsilon}$ have to be nice names with conditions from the dense subsets in (2), so that there are only $\Theta$ of them, and $\dot\QQ_{\beta,\varepsilon}$ is Knaster in $V^{\PP_\beta}$, not only in the extension by the coordinates it depends on, because the Knaster property is preserved by ccc extensions.

Isomorphisms between the forcings $\PP_X$ come from bijections of coordinates that respect the forcings of the iteration.

\begin{definition}\label{def:coherent}
Let $X,X'$ be closed. A bijection $\varphi\colon X\to X'$ is \emph{coherent} if it maps the indices of $\QQ_C$ in $X$ onto those in $X'$ as an admissible map (Lemma~\ref{lem:hechler-sym}, but now of size less than $\vartheta$), preserves stages, and for every $x\in X$ of positive stage satisfies $\varphi[X_x]=X_{\varphi(x)}$ and maps $\dot\QQ_x$ to $\dot\QQ_{\varphi(x)}$ by the isomorphism induced by $\varphi\restr X_x$.
\end{definition}

In the last condition $\varphi\restr X_x$ is coherent by induction on the stage, so the induced isomorphism is defined.

\begin{fact}[{\cite[Defs.~4.2, 4.3]{ShSp15}}]\label{fact:PC-iso}
A coherent bijection $\varphi\colon X\to X'$ induces an isomorphism $\kappa_\varphi\colon\PP_X\to\PP_{X'}$. These isomorphisms are compatible with restriction to closed subsets and with composition, and they preserve the forcing relation for the formula $R_{\mathrm{ad}}$.
\end{fact}

In the proof of the General Isomorphic Names Theorem, two members of the family are compared through the patterns of enumerations of their supports. For the iteration we use monotone enumerations. Fix a well-order of the indices of $\QQ_C$. For a closed set $X$ let $e_X$ enumerate first the indices of $\QQ_C$ in $X$ in increasing order, and then, stage by stage, the coordinates $(\beta,\varepsilon)\in X$ in increasing order of $\varepsilon$. Closed sets $X,X'$ have the same \emph{type} if $e_{X'}\circ e_X^{-1}$ is coherent. The type of $X$ is what remains of $\PP_X$ when every coordinate is replaced by its position in $e_X$: the order types of the indices and of each stage, the partition of the indices into fibers, the positions of the sets $X_x$ and, by recursion on the stage, the names $\dot\QQ_x$, now over the forcing on these positions. All this is coded by fewer than $\vartheta$ ordinals below $\vartheta$, so there are at most $\vartheta^{<\vartheta}=\vartheta$ types (compare \cite[after Def.~4.6]{ShSp15}).

The next lemma is the one point where the iteration needs more than the proof of the General Isomorphic Names Theorem. In the copy, a coordinate of positive stage that is taken from the thread must bring along the coordinates its forcing depends on, while a thread controls only finitely many positions at a time. In \cite{ShSp15} this is not needed, as the common root is closed.

\begin{lemma}\label{lem:determinacy}
Let $X,X'$ be closed sets of the same type, $\psi=e_{X'}\circ e_X^{-1}$, and let $x\in X$ be a coordinate of positive stage with $\psi(x)=x$. Then $\psi$ is the identity on $X_x$.
\end{lemma}
\begin{proof}
By coherence, $\psi$ maps $X_x$ onto $X_{\psi(x)}=X_x$. As $\psi$ preserves stages and both enumerations are monotone, $\psi$ is order preserving on the indices of $\QQ_C$ and on each stage. An order preserving bijection of a well-ordered set onto itself is the identity, so $\psi$ is the identity on $X_x$.
\end{proof}

Sections~\ref{sec:copy} and~\ref{sec:threads} extend to sequences of length less than $\vartheta$. For $\delta<\vartheta$, $\E\subseteq{}^\delta\hat I$ and a family $\Sc$ of sets of size less than $\vartheta$, a \emph{$\theta$-thread} for $(\E,\Sc)$ is defined as in Definition~\ref{def:thread}, with $\delta$ in place of $\omega$; clauses (b) and (c) still concern finite sets. Let $\Bd_\vartheta(\nu,\lambda)$ be $\Bd(\nu,\lambda)$ with the additional requirements $\theta_n>\vartheta$ and $\theta_n^{<\vartheta}<\nu$ for all $n$.

\begin{lemma}\label{lem:threads-theta}
Let $\delta<\vartheta$, $\E\subseteq{}^\delta\hat I$, and let $\Sc$ be a family of sets of size less than $\vartheta$.
\begin{enumerate}
\item If $\theta>\vartheta$ is regular, $\mu^{<\vartheta}<\theta$ for all $\mu<\theta$, and $|\E|\ge\theta$, then $(\E,\Sc)$ has a $\theta$-thread.
\item If $\Bd_\vartheta(\nu,\lambda)$ holds, $|\E|=\nu^+$ and $|\Sc|\le\lambda$, then $(\E,\Sc)$ has a $\nu^+$-thread.
\end{enumerate}
\end{lemma}
\begin{proof}
For (1), argue as in Lemma~\ref{lem:delta}, with the $\Delta$-system lemma for $\theta$ sets of size less than $\vartheta$ \cite[Ch.~II, Thm.~1.6]{Kun80}; this lemma and the pigeonhole arguments use $\mu^{<\vartheta}<\theta$ for $\mu<\theta$, and a set of size less than $\vartheta$ meets the non-root parts of fewer than $\vartheta$ members. For (2), argue as in Theorem~\ref{thm:trace}, with $\kappa_n=\theta_n^{<\vartheta}$ and with $\kappa_n$-good models that are closed under sequences of length less than $\vartheta$; they exist since $\kappa_n^{<\vartheta}=\kappa_n$ and $\vartheta$ is regular. That proof uses countability only for the length of the sequences and for the size of the sets in $\Sc$, and both are now less than $\vartheta<\theta_n$.
\end{proof}

\begin{theorem}\label{thm:PC}
Let $C$, $\vartheta$, $\Theta$ be as in Definition~\ref{def:PC}, and let $\lambda\notin C$ with $\vartheta<\lambda<\Theta$. Suppose there is a regular $\theta$ with $\vartheta<\theta\le\lambda$ and $C\cap[\theta,\lambda]=\emptyset$ such that (i) $\mu^{<\vartheta}<\theta$ for all $\mu<\theta$, or (ii) $\theta=\nu^+$ and $\Bd_\vartheta(\nu,\lambda)$ holds. Then $\PP_C$ forces that no a.d.\ family of size $\lambda$ is maximal.
\end{theorem}
\begin{proof}
Let $p\in\PP_C$ and nice names $\dot x_\xi$, $\xi<\lambda$, be such that $p\forces R_{\mathrm{ad}}(\dot x_\xi,\dot x_\eta)$ for $\xi\neq\eta$. We follow the proof of Theorem~\ref{thm:copy} to find a nice name $\dot x^*$ with $p\forces R_{\mathrm{ad}}(\dot x^*,\dot x_\eta)$ for every $\eta<\lambda$. For $\xi<\lambda$ choose a closed $S_\xi$ such that $p\in\PP_{S_\xi}$ and $\dot x_\xi$ is a $\PP_{S_\xi}$-name (Fact~\ref{fact:PC}(2) and \cite[(F)]{ShSp15}), and code $\dot x_\xi$ by the monotone enumeration of $S_\xi$, with the fibers of its indices of $\QQ_C$ added as positions as there. Types take the place of shapes. There are at most $\vartheta$ types and at most $\vartheta$ nice names over the dense subset of $\PP_X$ in Fact~\ref{fact:PC}(2), for each closed $X$, so there are at most $\vartheta<\theta$ patterns. Hence $\theta$ names have the same pattern, and Lemma~\ref{lem:threads-theta} gives a $\theta$-thread for their codes and the sets $S_\eta$, $\eta<\lambda$, together with their fibers.

The new code is built by recursion on the stages, as in \cite[$(\ast)_9$, $(\ast)_{10}$]{ShSp15}; the positions of $\QQ_C$ are treated as in Theorem~\ref{thm:copy}. A position of positive stage that is not free keeps its coordinate from the thread. By Lemma~\ref{lem:determinacy}, all members with this coordinate there agree on the positions its forcing depends on; by clause (c) of Definition~\ref{def:thread} these positions are not free, and by clause (b) the thread takes the same values there. At a free position of positive stage we choose a fresh coordinate whose forcing is the transported one, which exists since every forcing occurs $\Theta>\lambda$ times. So the map from the common representative to the new code is coherent, and $\dot x^*$ is the image of the common name under the isomorphism it induces.

For $\eta<\lambda$, clause (a) gives a member $\gamma\neq\eta$ with the same trace on $S_\eta$ as the thread. As in Theorem~\ref{thm:copy}, this gives a coherent bijection from $S_\gamma\cup S_\eta$ onto the range of the new code together with $S_\eta$, which is the identity on $S_\eta$ and maps $\dot x_\gamma$ to $\dot x^*$. By Fact~\ref{fact:PC-iso}, $p\forces R_{\mathrm{ad}}(\dot x^*,\dot x_\eta)$.
\end{proof}

\begin{corollary}\label{cor:PC}
Assume that $\GCH$ holds below $\aleph_\omega$ and $\aleph_\omega^{\aleph_0}=\aleph_{\omega+2}$. Let $C$ be a potential mad spectrum with $\min C=\aleph_k$ for some $1\le k<\omega$ and $\max C=\aleph_{\omega+2}$. Then $\PP_C$ forces $\spec(\a)=C$; in particular, $\a=\aleph_k$. If $k=1$, it suffices to assume $\CH$ and $\aleph_\omega^{\aleph_0}=\aleph_{\omega+2}$.
\end{corollary}
\begin{proof}
Definition~\ref{def:PC} applies: $\aleph_k^{<\aleph_k}=\aleph_k$, and $\aleph_{\omega+2}^{<\aleph_k}=\aleph_{\omega+2}$ since $\aleph_\omega^{\aleph_{k-1}}=\aleph_\omega^{\aleph_0}$. Fact~\ref{fact:PC}(3) gives $C\subseteq\spec(\a)\subseteq[\aleph_k,\aleph_{\omega+2}]$. We exclude the other cardinals as in Corollary~\ref{cor:QC-spec}, by Theorem~\ref{thm:PC}(i), using $\mu^{<\aleph_k}<\aleph_m$ for $\mu<\aleph_m$ and $k<m<\omega$, and by Theorem~\ref{thm:PC}(ii) at $\aleph_{\omega+1}$; $\Bd_{\aleph_k}(\aleph_\omega,\aleph_{\omega+1})$ follows from Proposition~\ref{prop:pcf}, after removing the $\theta_n\le\aleph_k$. This cardinal arithmetic follows from $\GCH$ below $\aleph_\omega$, and for $k=1$ from $\CH$.
\end{proof}

\section{Borel and closed partitions}\label{sec:borel}

$\spec(\mathrm{Borel})$ is the set of sizes of partitions of $\RR$ into uncountably many Borel sets, and $\spec(\mathrm{closed})$ the set of sizes of partitions of $\RR$ into at least two closed sets; such partitions are uncountable (Sierpi\'nski), so $\spec(\mathrm{closed})\subseteq\spec(\mathrm{Borel})$ \cite[\S1]{Bri24a}. In \cite{FSch25}, Fischer and the author proved that a variant of Brian's forcing \cite{Bri24a} has the same kind of symmetries between complete subforcings as products of Hechler forcings, so the General Isomorphic Names Theorem applies to it as well.

\subsection{The forcing for \texorpdfstring{$\aT$}{aT}}
Let $C$ be a set of uncountable cardinals with $\min C=\aleph_1$ such that $\Theta=\max C$ exists and $\Theta^{\aleph_0}=\Theta$. As for $\QQ_C$, let $\bar\mu_C=\langle\mu_c:c\in K\rangle$ list every element of $C$ below $\Theta$ once and $\Theta$ exactly $\Theta$ times, and let $I=I_{\bar\mu_C}$ (Definitions~\ref{def:product} and~\ref{def:pms}); as there, the elements of $K$ are the fibers. The forcing $\PP$ for $C$ is the forcing $\PP^\Psi_{\aleph_1}$ of \cite[Def.~4.10]{FSch25} for $\Psi(c)=\mu_c$, as in \cite[\S9]{FSch25}. In \cite{FSch25}, $\GCH$ and further conditions on $C$ are assumed, among them (S), but they are used only in \cite[\S9]{FSch25}, for computing $\c$ and for excluding cardinals. We use only the following features.
\begin{itemize}
\item $\PP$ is a finite support iteration of length $\omega_1$ whose first step adds Cohen reals with indices in $I$. Each later stage adds, for every fiber $c$, countably many trees that diagonalize the trees of fiber $c$ added before.
\item Every countable $\Phi$, given by countably many fibers and countably many indices in each of them, determines an iteration $\PP^\Phi_{\aleph_1}$ that embeds completely into $\PP$ \cite[Thm.~7.1]{FSch25}. A bijection between two such $\Phi$ that maps fibers to fibers, possibly of different sizes, induces an isomorphism of their iterations, and these isomorphisms respect composition and restriction \cite[Def.~8.1, Cor.~8.14, Lemmas~8.16--8.18]{FSch25}.
\item Let $D$ be defined like the set of nice conditions in \cite[Def.~6.4]{FSch25}, except that the nice names for reals in $p(\alpha)$ have to be nice names below $p\restr\alpha$ itself, not only below some weaker condition. The proof of \cite[Lemma~6.7]{FSch25} shows that $D$ is dense in $\PP$. Conditions in $D$, and nice names for reals, have countable \emph{hereditary supports}, which consist of fibers and indices \cite[Def.~6.8]{FSch25}.
\end{itemize}

\begin{lemma}\label{lem:aT-sym}
Assume $\CH$. With $I=I_{\bar\mu_C}$, $\fib(c,\alpha)=c$, the hereditary supports of \cite[Def.~6.8]{FSch25}, and $\bar\varphi$ the transport of conditions and names along the isomorphism $\kappa^{\aleph_1}_{\mathbf x}$ of \cite[Cor.~8.14]{FSch25}, where $\mathbf x$ is the isomorphism of indexing functions \cite[Def.~8.1]{FSch25} that $\varphi$ determines, the dense set $D$ is a symmetric system with $\varkappa=\aleph_1$. The formula
\[
R_B(x,y):\quad x,y\text{ are Borel codes of nonempty disjoint sets}
\]
is invariant.
\end{lemma}
\begin{proof}
Clauses (1)--(3) of Definition~\ref{def:symsys} hold: $\PP$ is ccc \cite[\S4]{FSch25}, every fiber $\{c\}\times\mu_c$ is infinite, and hereditary supports are countable and contain the fiber of each of their indices \cite[Def.~6.8]{FSch25}; the support of a nice name is the union of the supports of its conditions.

An admissible $\varphi$ with $Z=\supp(z)\subseteq\dom(\varphi)$ determines an isomorphism $\mathbf x$ from the countable indexing function given by $Z$ to the one given by $\varphi[Z]$. We let $\bar\varphi(z)$ be the image of $z$ under the isomorphism $\kappa^{\aleph_1}_{\mathbf x}$ between the corresponding complete subforcings of $\PP$ \cite[Thm.~7.1]{FSch25}. This uses two facts that are implicit in \cite[\S9]{FSch25} and follow by induction on $\alpha\le\omega_1$: a condition in $D$ or a nice name with hereditary support in $\Phi$ belongs to $\PP^\Phi_{\aleph_1}$, and $\kappa^{\aleph_1}_{\mathbf x}$ maps $D$ to $D$ and moves hereditary supports along $\mathbf x$. At successors, the antichains of a name in $p(\alpha)$ consist of conditions with hereditary support in $\Phi$ and are maximal below $p\restr\alpha$, whose hereditary support also lies in $\Phi$. So (S1) holds; (S2) and (S3) follow from \cite[Cor.~8.14, Lemmas~8.16--8.18]{FSch25}, and $\varkappa=\aleph_1$ works by the count in \cite[Lemma~6.9]{FSch25} and $\CH$.

Invariance follows as in Lemma~\ref{lem:hechler-sym}, with the complete subforcings given by the supports of $q$, $\dot x$ and $\dot y$, and with Mostowski absoluteness in place of the arithmetic case, as $R_B$ is a conjunction of $\Sigma^1_1$ and $\Pi^1_1$ formulas. For closed sets this is the argument of \cite[\S9]{FSch25}.
\end{proof}

\pagebreak[3]
\subsection{The spectra and Brian's questions}

\begin{theorem}\label{thm:aT-spec}
Assume $\CH$, and let $C$, $\Theta$ and $\PP$ be as above.
\begin{enumerate}
\item $\PP$ is ccc and forces $\c=\Theta$ and $C\subseteq\spec(\mathrm{closed})\subseteq\spec(\mathrm{Borel})$.
\item Let $\theta\le\lambda$ be cardinals with $\theta$ regular, $\theta>\aleph_1$ and $C\cap[\theta,\lambda]=\emptyset$, such that (i) $\mu^{\aleph_0}<\theta$ for all $\mu<\theta$, or (ii) $\theta=\nu^+$ and $\Bd(\nu,\lambda)$ holds. Then $\PP$ forces $\lambda\notin\spec(\mathrm{Borel})$.
\end{enumerate}
\end{theorem}

Clause (i) of (2) is the exclusion argument of \cite[\S9]{FSch25}, written there for closed sets and under $\GCH$; for Borel sets, with automorphisms of the whole forcing, it is Brian's argument \cite[proof of Thm.~3.2]{Bri24a}.
\begin{proof}
Part (1) is shown in \cite[\S4 and proof of Main Thm.~3.1]{FSch25}, where the bound on $\c$ uses only $\Theta^{\aleph_0}=\Theta$, with \cite[Lemma~2.2]{Bri24a} to pass from partitions of $2^\omega$ into $F_\sigma$ sets to partitions of $\RR$ into closed sets.

Part (2) follows as Corollary~\ref{cor:exclusion-TP}, with Borel codes and $R_B$ in place of $R_{\mathrm{ad}}$. By Lemma~\ref{lem:aT-sym}, Theorem~\ref{thm:copy} applies with $\varkappa=\aleph_1<\theta$, since the fibers have sizes in $C$, there are $|K|=\Theta\in C$ of them, and $\TP(\theta,\lambda)$ holds by Lemma~\ref{lem:delta} in case (i) and by Theorem~\ref{thm:trace} in case (ii). The new name codes a nonempty Borel set disjoint from every member of the given family, so this family does not cover $\RR$.
\end{proof}

\begin{corollary}[Theorem~\ref{thmB}]\label{cor:borel}
Assume $\CH$ and $\aleph_\omega^{\aleph_0}=\aleph_{\omega+2}$. Let $C$ be a set of cardinals that is closed under singular limits, with $\min C=\aleph_1$ and $\max C=\aleph_{\omega+2}$. Then the forcing $\PP$ for $C$ forces $\spec(\mathrm{closed})=\spec(\mathrm{Borel})=C$. In particular, relative to a measurable cardinal $\kappa$ with $o(\kappa)=\kappa^{++}$ it is consistent that $\aleph_\omega\in\spec(\mathrm{closed})$ and $\aleph_{\omega+1}\notin\spec(\mathrm{Borel})$.
\end{corollary}
\begin{proof}
By Hausdorff's formula $\aleph_{\omega+2}^{\aleph_0}=\aleph_{\omega+2}$, so Theorem~\ref{thm:aT-spec}(1) gives $C\subseteq\spec(\mathrm{closed})\subseteq\spec(\mathrm{Borel})\subseteq[\aleph_1,\aleph_{\omega+2}]$, and Theorem~\ref{thm:aT-spec}(2) excludes the other cardinals as in the proof of Corollary~\ref{cor:QC-spec}. The last sentence follows with $C=\{\aleph_1,\aleph_\omega,\aleph_{\omega+2}\}$ and Fact~\ref{fact:LC}(1).
\end{proof}

\begin{remark}\label{rem:brian-zfc}
In these models $\cf([\aleph_\omega]^{\aleph_0})=\aleph_{\omega+2}=\c$, since ccc forcings do not change $\cf([\aleph_\omega]^{\aleph_0})$. So Brian's ZFC theorems \cite[Thms.~3.2, 4.3]{Bri24b} only give $\c\in\spec(\mathrm{Borel})$ here, and by \cite[Thm.~2.4]{Bri24b} $0^\dagger$ exists. Corollary~\ref{cor:borel} answers \cite[Q.~3.14]{Bri24a} and \cite[Qs.~3.4, 3.5]{Bri24b}, but not \cite[Q.~3.6]{Bri24b}, whether $\lambda\in\spec(\mathrm{Borel})$ and $\cf([\lambda]^{\aleph_0})\notin\spec(\mathrm{Borel})$ are consistent.
\end{remark}

\section{The argument of Shelah and Spinas}\label{sec:shsp}

Shelah and Spinas \cite{ShSp15} stated that every potential mad spectrum $C$ (Definition~\ref{def:pms}) is the mad spectrum of a ccc extension, under assumptions on $\min C$ and $\max C$: by the product $\QQ_C$ if $\min C=\aleph_1=2^{\aleph_0}$ \cite[Thm.~3.1]{ShSp15}, and by the iteration $\PP_C$ if $\vartheta=\min C$ satisfies $\vartheta^{<\vartheta}=\vartheta$ and $(\max C)^{<\vartheta}=\max C$ \cite[Thm.~4.1]{ShSp15}. Under $\GCH$ this would give $\aleph_\omega\in\spec(\a)\not\ni\aleph_{\omega+1}$. In this section we explain, in the setting of Sections~\ref{sec:copy} and~\ref{sec:threads}, why one step of their argument does not go through when $\lambda=\nu^+$ for a singular $\nu\in C$ of countable cofinality.

\subsection{Two cases}
Their exclusion argument for $\lambda\notin C$, $\lambda<\max C$, distinguishes two cases. Let $\sigma\le\lambda$ be the least regular uncountable cardinal with $[\sigma,\lambda]\cap C=\emptyset$, and $\chi=\min\{\mu:\mu^{\aleph_0}\ge\sigma\}$. \emph{Case~A} is $\chi=\sigma$; then the $\Delta$-system lemma applies, and this is clause (i) of Theorem~\ref{thm:exclusion} with $\theta=\sigma$. \emph{Case~B} is $\chi<\sigma$; then $\chi>\aleph_1$ and $\cf\chi=\omega$. The case $\lambda=\nu^+$ falls into Case~B if $\mu^{\aleph_0}<\nu$ for all $\mu<\nu$; this holds for every $\nu$ under $\GCH$, and for $\nu=\aleph_\omega$, as in Raghavan's question, under $\CH$:

\begin{proposition}\label{lem:caseB}
Let $\nu\in C$ be singular of countable cofinality with $\nu^+\notin C$, and suppose that $\mu^{\aleph_0}<\nu$ for all $\mu<\nu$. Then $\lambda=\nu^+$ is in Case~B, with $\sigma=\nu^+$ and $\chi=\nu$.
\end{proposition}
\begin{proof}
As $\nu\in C$, no regular cardinal below $\nu^+$ qualifies in the definition of $\sigma$, so $\sigma=\nu^+$. As $\mu^{\aleph_0}<\nu$ for $\mu<\nu$, and $\nu^{\aleph_0}>\nu$ by K\"onig's theorem, $\chi=\nu<\sigma$.
\end{proof}

\subsection{Case B}
Let $\langle\dot B_\alpha:\alpha<\lambda\rangle$ be $\QQ_C$-names for an a.d.\ family. Each $\dot B_\alpha$ is a Borel function of the generic reals at countably many indices; in \cite[proof of Thm.~3.1]{ShSp15} the factors $\mu(\alpha,n)$ and the indices $\xi(\alpha,n,m)<\mu(\alpha,n)$ involved are listed without repetitions and coded as one sequence $\zeta_\alpha$ of length $\omega\cdot\omega$, with $\zeta_\alpha(n)=\mu(\alpha,n)$ and $\zeta_\alpha(\omega\cdot(n+1)+m)=\xi(\alpha,n,m)$. We call the Borel function together with $\zeta_\alpha$ a \emph{representation} of $\dot B_\alpha$. In Case~B, once representations are fixed, Fodor's lemma and \cite[Claim~7.0]{Sh620} give the following decomposition of the positions.

\begin{fact}[{\cite[$(\ast)_2$]{ShSp15}}]\label{fact:star2}
There are an unbounded $Y\subseteq\sigma$, a partition $\omega\cdot\omega=w_0\cup w_1\cup w_2$ and ordinals $\beta^*(i)$, $i\in w_0\cup w_1$, such that for all $\alpha\in Y$:
\begin{enumerate}[(a)]
\item $\zeta_\alpha\restr w_0=\beta^*\restr w_0$;
\item for $i\in w_1$, $\cf(\beta^*(i))>\aleph_1$ and $\zeta_\alpha(i)<\beta^*(i)$, and for every $\gamma\in\prod_{i\in w_1}\beta^*(i)$ there are $\sigma$ many $\alpha\in Y$ with $\gamma(i)<\zeta_\alpha(i)$ for all $i\in w_1$;
\item for $i\in w_2$, $\zeta_\alpha(i)$ is not a value of $\zeta_\beta$ for any $\beta<\alpha$.
\end{enumerate}
\end{fact}

The new name $\dot B_\lambda$ uses the root values at $w_0$, fresh copies of $\max C$ at factor positions outside $w_0$, and, at index positions outside $w_0$ under a factor position in $w_0$, fresh indices of that factor \cite[$(\ast)_3$]{ShSp15}:
\begin{enumerate}
\item[$(\ast)_3$(d)] if $n\in w_0$ and $\omega\cdot(n+1)+m\notin w_0$, then $\xi(\lambda,n,m)$ is the $m$-th element of $\mu(\lambda,n)\setminus\{\xi(\beta,n_1,m_1):\beta<\lambda,\ n_1,m_1<\omega\}$.
\end{enumerate}
The justification in \cite{ShSp15} is that $\mu(\lambda,n)\ge\sigma$ by (b) and (c), hence $\mu(\lambda,n)>\lambda$. For positions in $w_2$ this is right: $\sigma$ many members have pairwise distinct values below $\mu(\lambda,n)$. For positions in $w_1$ it is not: the values there are only cofinal below an ordinal $\beta^*(i)$ with $\cf(\beta^*(i))>\aleph_1$, which may lie in a factor of size less than $\sigma$, and all indices of that factor may be used by members of the family.

In the terms of Section~\ref{sec:copy}, Fact~\ref{fact:star2} provides an object with three kinds of positions, whereas a thread has only two, the positions in its domain and the free positions, and the proof of the General Isomorphic Names Theorem puts free positions only where fresh indices exist (Remark~\ref{rem:fresh}). Under $\Bd(\nu,\lambda)$, Theorem~\ref{thm:trace} turns every position of the third kind into a root position or a free one; under $\GCH$ this is impossible in general (Proposition~\ref{prop:sharp}).

\subsection{A family without fresh indices}
Let $\nu\in C$ be singular of countable cofinality, say $\nu=\aleph_\omega$. The factor $\bbH_\nu$ of $\QQ_C$ adds generic sets $\dot A_{(\nu,\xi)}$, $\xi<\nu$. Each member of the following family codes an $\omega$-sequence of them. Under $\GCH$ there are only $\nu^+$ such sequences, so we use them all.

\begin{proposition}\label{prop:family}
Assume $\GCH$. Let $C$ be a potential mad spectrum with $\min C=\aleph_1$, let $\nu\in C$ be singular of countable cofinality with $\nu^+\notin C$, and let $\lambda=\nu^+$. Let $\langle f_\alpha:\alpha<\lambda\rangle$ be a one-to-one enumeration of ${}^\omega\nu$, let $\pi\colon\omega\times([\omega]^{<\omega})^{<\omega}\to\omega$ be a bijection, and
\[
\dot B_\alpha=\bigl\{\pi\bigl(n,\langle\dot A_{(\nu,f_\alpha(k))}\cap n:k\le n\rangle\bigr):n<\omega\bigr\}.
\]
Then the $\dot B_\alpha$ are forced to be infinite and pairwise almost disjoint. For every choice of representations of the $\dot B_\alpha$ and every decomposition as in Fact~\ref{fact:star2}, some position in $w_1$ lies under a factor position in $w_0$ whose factor is $\nu$, and every index of this factor is used by some $\dot B_\beta$. So the set in $(\ast)_3$(d) is empty.
\end{proposition}
\begin{proof}
Each $\dot B_\alpha$ has exactly one element for every $n$. Let $\alpha\neq\beta$, and let $j$ be such that $f_\alpha(j)\neq f_\beta(j)$. The generic sets with these two indices are forced to be different, so for all large $n$ they have different intersections with $n$, and the elements of $\dot B_\alpha$ and $\dot B_\beta$ for $n$ are different. As $\pi$ is injective, $\dot B_\alpha\cap\dot B_\beta$ is finite.

In every representation of $\dot B_\alpha$, the sequence $\zeta_\alpha$ lists the factor $\nu$ and, under it, the index $f_\alpha(k)$ for every $k$: $\dot B_\alpha$ determines $\dot A_{(\nu,f_\alpha(k))}$, while every condition has two extensions that disagree about this set but have the same restriction to the other indices, and this restriction is a projection \cite[Claim~2.8]{ShSp15}. So every index of $\nu$ is used by some $\dot B_\beta$.

Now fix representations and a decomposition as in Fact~\ref{fact:star2}. By Proposition~\ref{lem:caseB}, $\sigma=\lambda$, so $|Y|=\lambda$. For $\alpha\in Y\setminus\{\min Y\}$, the factor position of $\nu$ in $\zeta_\alpha$ is not in $w_2$, by (c). By (b) there is such an $\alpha$ with $\zeta_\alpha(i)>\nu$ for all $i\in w_1$ with $\beta^*(i)>\nu$; as $\zeta_\alpha(i)<\nu$ for the other $i\in w_1$, the factor position of $\nu$ in $\zeta_\alpha$ is not in $w_1$ either. So $\nu$ sits at a factor position $n\in w_0$, the same for all $\alpha\in Y$. The index positions under $n$ are not in $w_2$, since by (c) this would give $\lambda$ many different indices below $\nu$. If they were all in $w_0$, then the functions $f_\alpha$, $\alpha\in Y$, would all have their values in the same countable set, so $|Y|\le2^{\aleph_0}<\lambda$. So some index position under $n$ lies in $w_1$.
\end{proof}

The failure is not a matter of bookkeeping. In \cite[$(\ast)_1$]{ShSp15} the new name has to be, for every $\alpha<\lambda$, the image of some $\dot B_\beta$ under a partial automorphism that fixes $\dot B_\alpha$. For our family, every such image is a member of the family:

\begin{proposition}\label{prop:rigid}
Let $\langle\dot B_\alpha:\alpha<\lambda\rangle$ be the family of Proposition~\ref{prop:family} and $y\in\paut_C$ a partial automorphism \cite[Def.~2.7(4)]{ShSp15}. Suppose that for some $\alpha<\lambda$ some condition forces $\kappa_y(\dot B_\alpha)$ and $\dot B_\alpha$ to be equal up to a finite set. If $\beta<\lambda$ and $\kappa_y(\dot B_\beta)$ is defined, then $\forces\kappa_y(\dot B_\beta)=\dot B_\gamma$ for some $\gamma<\lambda$. Thus, if one member is fixed, every copy of another is already in the family.
\end{proposition}
\begin{proof}
By the proof of Proposition~\ref{prop:family}, the indices $f_\alpha(k)$ and $f_\beta(k)$, $k<\omega$, of the factor $\nu$ are in the domain of $y$. Let $y$ map the factor $\nu$ to the factor $c$, and its indices by $h$. Then $\kappa_y(\dot B_\alpha)$ is obtained from the generic sets with indices $(c,h(f_\alpha(k)))$, $k<\omega$, in the same way as $\dot B_\alpha$ from those with indices $(\nu,f_\alpha(k))$, and likewise for $\beta$. If these two sequences of indices were different, then $\kappa_y(\dot B_\alpha)\cap\dot B_\alpha$ would be forced to be finite, as in the proof of Proposition~\ref{prop:family}, contradicting the hypothesis. So $c=\nu$, and $\kappa_y(\dot B_\beta)=\dot B_\gamma$ for the $\gamma$ with $f_\gamma=h\circ f_\beta$.
\end{proof}

\begin{remark}\label{rem:notmax}
The family of Proposition~\ref{prop:family} is not maximal: the set obtained in the same way from a sequence of indices of another factor is a.d.\ from all its members. So Propositions~\ref{prop:family} and~\ref{prop:rigid} concern the argument, not the statement of \cite[Thm.~3.1]{ShSp15}.
\end{remark}

\subsection{The iteration}
The exclusion argument for the iteration $\PP_C$ \cite[pp.~912--915]{ShSp15} repeats Case~B for supports of size less than $\vartheta=\min C$. A bookkeeping of names makes partial automorphisms of $\QQ_C$ extend through the iteration \cite[Defs.~4.2, 4.3]{ShSp15}; $(\ast)_8$ plays the role of Fact~\ref{fact:star2}, and the new name is built by $(\ast)_{10}$, whose clause (d) is $(\ast)_3$(d) with the justification ``as in $(\ast)_3$(d) this choice is possible''. The indices of the later iterands can always be chosen fresh, since each iterand occurs $\max C$ times. So the step that fails is again the choice of fresh indices in the product $\QQ_C$; the iteration neither causes this nor repairs it.

\begin{proposition}\label{prop:PC}
Assume $\GCH$, and let $C$ satisfy the assumptions of \cite[Thm.~4.1]{ShSp15}, with $\vartheta=\min C$. Then Propositions~\ref{prop:family} and~\ref{prop:rigid} hold for $\PP_C$ and every $\nu\in C$ as in Proposition~\ref{prop:family}, with $(\ast)_8$ and $(\ast)_{10}$(d) in place of Fact~\ref{fact:star2} and $(\ast)_3$(d), and with the partial automorphisms of \cite[Def.~4.3]{ShSp15} in place of $\paut_C$.
\end{proposition}
\begin{proof}
The family consists of names for the first iterand $\QQ_C\cs\PP_C$, and every partial automorphism of \cite[Def.~4.3]{ShSp15} acts on $\QQ_C$ as an element of $\paut_C$. So the proofs of Propositions~\ref{prop:family} and~\ref{prop:rigid} go through, with restrictions to closed sets \cite[(K)]{ShSp15} as the projections. The only difference is that the indices under the position of $\nu$ now form a set of size less than $\vartheta$; it has at most $\vartheta^{<\vartheta}=\vartheta<\lambda$ countable sequences.
\end{proof}

This shows that under $\GCH$ a proof for the case $\lambda=\nu^+$, with $\nu\in C$ singular of countable cofinality, needs a different argument. It has to use more than the supports and symmetries of a symmetric system, for instance something specific to mad families. Otherwise it would also apply to the forcing $\PP$ and the formula $R_B$ of Section~\ref{sec:borel} (Lemma~\ref{lem:aT-sym}), and over $L$, with $C=\{\aleph_1,\aleph_\omega,\aleph_{\omega+2}\}$, it would give $\aleph_\omega\in\spec(\mathrm{Borel})\not\ni\aleph_{\omega+1}$ (Theorem~\ref{thm:aT-spec}(1)). This contradicts Brian's theorem \cite[Thm.~3.3]{Bri24b}, as set forcing over $L$ does not add $0^\dagger$.

\section{Questions}\label{sec:questions}

\subsection{Raghavan's question under GCH}\label{subsec:gch}
Over ground models with $\CH$ and $\aleph_\omega^{\aleph_0}=\aleph_{\omega+2}$, the product $\bbH_{\aleph_\omega}\times\bbH_{\aleph_{\omega+2}}$ forces $\aleph_{\omega+1}\notin\spec(\a)$ (Theorem~\ref{thm:exclusion} with Proposition~\ref{prop:pcf}). Under $\GCH$ we do not know this.

\begin{question}\label{q:CI}
Assume $\GCH$, for instance $V=L$. Is $\aleph_{\omega+1}\in\spec(\a)$ in $V^{\bbH_{\aleph_\omega}\times\bbH_{\aleph_{\omega+2}}}$?
\end{question}

Over $V^{\bbH_{\aleph_\omega}}$, every real added by the second factor is added by a countable, hence Cohen, forcing. So a mad family of size $\aleph_{\omega+1}$ in $V^{\bbH_{\aleph_\omega}}$ that survives one Cohen real gives a positive answer:

\begin{proposition}\label{prop:reduction}
Assume $\CH$, and suppose that in $V^{\bbH_{\aleph_\omega}}$ there is a mad family of size $\aleph_{\omega+1}$ that remains mad after adding a Cohen real. Then every product $\bbH_{\bar\mu}$ with a factor of size $\aleph_\omega$ forces $\aleph_{\omega+1}\in\spec(\a)$. In particular, over $V$ the product $\QQ_C$ does not witness \cite[Thm.~3.1]{ShSp15} for any potential mad spectrum $C$ with $\min C=\aleph_1$ and $\aleph_\omega\in C\not\ni\aleph_{\omega+1}$.
\end{proposition}
\begin{proof}
Let $\bar\mu'$ be $\bar\mu$ without one member equal to $\aleph_\omega$, so $\bbH_{\bar\mu}\cong\bbH_{\aleph_\omega}\times\bbH_{\bar\mu'}$; we may assume that $\bar\mu'$ is nonempty. Let $G\times G'$ be generic for this product, and let $\A\in V[G]$ be a mad family of size $\aleph_{\omega+1}$ that remains mad after adding a Cohen real. Since conditions are finite and cardinals are preserved, $\bbH_{\bar\mu'}$ is the same forcing in $V[G]$ as in $V$. So we can repeat the proof of Corollary~\ref{cor:aleph1} over $V[G]$, with $\A$ in place of Kunen's family: by Fact~\ref{fact:product}(2), (5) in $V[G]$, every real of $V[G][G']$ lies in $V[G]$ or in an extension of $V[G]$ by a Cohen real, and $\A$ is mad there. Hence $\A$ is mad in $V[G][G']$, and it still has size $\aleph_{\omega+1}$ by the ccc.

For the last sentence, note that by $\CH$ every such $C$ satisfies the assumptions of \cite[Thm.~3.1]{ShSp15}, and that the forcing used there is the product $\QQ_C$ (Definition~\ref{def:pms}). As $\aleph_\omega\in C$, it has a factor of size $\aleph_\omega$, so it forces $\aleph_{\omega+1}\in\spec(\a)\setminus C$.
\end{proof}

Under $\GCH$, $V^{\bbH_{\aleph_\omega}}$ satisfies $\c=\aleph_{\omega+1}$, so mad families of size $\aleph_{\omega+1}$ exist there. Whether one of them is Cohen-indestructible is open; if $\QQ_C$ witnesses \cite[Thm.~3.1]{ShSp15} for some $C$ as in Proposition~\ref{prop:reduction}, then none is.

\subsection{The threshold \texorpdfstring{$\cf([\nu]^{\aleph_0})$}{cf([nu]\textasciicircum aleph0)}}
In the models of Theorems~\ref{thmA} and~\ref{thmB} every cardinal strictly between $\nu=\aleph_\omega$ and $\nu^{\aleph_0}=\cf([\nu]^{\aleph_0})$ is omitted. The method stops at $\cf([\nu]^{\aleph_0})$ at the latest (Proposition~\ref{prop:sharp}). For Borel partitions Brian proved in $\ZFC$: if there is a cofinal Kurepa family in $[\kappa]^{\aleph_0}$ and $\kappa\in\spec(\mathrm{Borel})$, then $\cf([\kappa]^{\aleph_0})\in\spec(\mathrm{Borel})$ \cite[Thm.~3.2]{Bri24b}. If $0^\dagger$ does not exist, such families exist and $\cf([\kappa]^{\aleph_0})=\kappa^+$ for $\cf\kappa=\omega$ \cite[Thm.~2.4]{Bri24b}.

\begin{question}\label{q:threshold}
Let $\nu\in\spec(\a)$ with $\cf\nu=\omega$.
\begin{enumerate}[(a)]
\item Is $\cf([\nu]^{\aleph_0})\in\spec(\a)$?
\item Is $\cf([\nu]^{\aleph_0})\in\spec(\a)$ if there is a cofinal Kurepa family in $[\nu]^{\aleph_0}$?
\item Is $\nu^+\in\spec(\a)$ if $0^\dagger$ does not exist?
\end{enumerate}
\end{question}

A positive answer to (a) gives one to (b), and a positive answer to (b) gives one to (c). Each of them would decide the Shelah--Spinas case negatively:

\begin{proposition}\label{prop:conj-refute}
Let $C$ be a potential mad spectrum with $\min C=\aleph_1$ and $\aleph_\omega\in C\not\ni\aleph_{\omega+1}$, and let $V\models\CH+\aleph_\omega^{\aleph_0}=\aleph_{\omega+1}$. A positive answer to Question~\ref{q:threshold}(a) refutes \cite[Thms.~3.1, 4.1]{ShSp15} for $C$ over $V$; so does a positive answer to (b) if $V$ has a cofinal Kurepa family in $[\aleph_\omega]^{\aleph_0}$, and to (c) if $V=L$.
\end{proposition}
\begin{proof}
By $\CH$, $C$ satisfies the assumptions of both theorems, which state that some ccc forcing forces $\spec(\a)=C$. So it suffices that $\aleph_\omega\in\spec(\a)$ implies $\aleph_{\omega+1}\in\spec(\a)$ in every ccc extension $V[G]$. By the ccc, every countable set of ordinals in $V[G]$ is contained in a countable set in $V$. Hence $\cf([\aleph_\omega]^{\aleph_0})=\aleph_{\omega+1}$ in $V[G]$ as in $V$, which gives (a). For (b), a cofinal Kurepa family $\mathcal F\in V$ also remains one in $V[G]$: if $X\in V[G]$ is contained in a countable $X'\in V$, then $\{X\cap Y:Y\in\mathcal F\}$ is countable because $\{X'\cap Y:Y\in\mathcal F\}$ is. For (c), set forcing over $L$ does not add $0^\dagger$.
\end{proof}

\subsection{Consistency strength}
If there is a measurable cardinal $\kappa$ with $o(\kappa)=\kappa^{++}$, then both $\aleph_\omega\in\spec(\a)\not\ni\aleph_{\omega+1}$ and $\aleph_\omega\in\spec(\mathrm{Borel})\not\ni\aleph_{\omega+1}$ are consistent (Corollaries~\ref{cor:con} and~\ref{cor:borel}).

\begin{question}\label{q:LC}
What is the exact consistency strength of these two statements?
\end{question}

For $\spec(\a)$ we know no lower bound. Our method needs a failure of $\SCH$ in the ground model (Remark~\ref{rem:Bd}), but another method might not.

For $\spec(\mathrm{Borel})$, suppose that $\aleph_\omega\in\spec(\mathrm{Borel})\not\ni\aleph_{\omega+1}$. Then $\aleph_\omega<2^{\aleph_0}$, as $\cf(2^{\aleph_0})>\omega$, and by \cite[Thm.~3.2]{Bri24b} there are two cases:
\begin{itemize}
\item $\cf([\aleph_\omega]^{\aleph_0})=\aleph_{\omega+1}$, and there is no cofinal Kurepa family in $[\aleph_\omega]^{\aleph_0}$. Then there is an inner model with a Woodin cardinal \cite[proof of Thm.~2.4]{Bri24b}, which is much more than $o(\kappa)=\kappa^{++}$.
\item $\cf([\aleph_\omega]^{\aleph_0})>\aleph_{\omega+1}$, as in the models of Theorem~\ref{thmB} (Remark~\ref{rem:brian-zfc}). Then $0^\dagger$ exists \cite[Thm.~2.4]{Bri24b}, but we know no better lower bound. Gitik's lower bound for the failure of $\SCH$ (Fact~\ref{fact:LC}(3)) does not apply, since $\aleph_\omega<2^{\aleph_0}$.
\end{itemize}
So if the answer to the following question is positive, then the exact consistency strength of $\aleph_\omega\in\spec(\mathrm{Borel})\not\ni\aleph_{\omega+1}$ is a measurable cardinal $\kappa$ with $o(\kappa)=\kappa^{++}$.

\begin{question}\label{q:cofLC}
Does the consistency of ``$\aleph_\omega<2^{\aleph_0}$ and $\cf([\aleph_\omega]^{\aleph_0})>\aleph_{\omega+1}$'' imply the consistency of a measurable cardinal $\kappa$ with $o(\kappa)=\kappa^{++}$?
\end{question}


\end{document}